\UseRawInputEncoding
\documentclass{amsart}

\usepackage[T1]{fontenc}
\usepackage[utf8]{inputenc}
\usepackage{amsmath,amssymb,amsthm,color}
\usepackage{graphicx}
\usepackage[letterpaper,top=2cm,bottom=2cm,left=3cm,right=3cm]{geometry}
\usepackage{hyperref}
\newcounter{newcounter}[section]
\numberwithin{equation}{section}
\numberwithin{newcounter}{section}
\numberwithin{figure}{section}
\numberwithin{footnote}{section}
\newtheorem{thm}[newcounter]{Theorem}
\newtheorem{prop}[newcounter]{Proposition}
\newtheorem{lem}[newcounter]{Lemma}
\newtheorem{cor}[newcounter]{Corollary}

\theoremstyle{definition}
\newtheorem{defi}[newcounter]{Definition}

\theoremstyle{remark}
\newtheorem{rem}[newcounter]{Remark}

\newcommand{\R}{\mathbb R}
\newcommand{\C}{\mathbb C}
\newcommand{\Z}{\mathbb Z}
\newcommand{\N}{\mathbb N}
\newcommand{\Q}{\mathbb Q}
\newcommand{\D}{\mathbb D}

\newcommand{\id}{\operatorname{id}}
\newcommand{\rot}{\operatorname{rot}}
\newcommand{\vol}{\operatorname{vol}}
\newcommand{\Int}{\operatorname{int}}
\newcommand{\Sp}{\operatorname{Sp}}

\newcommand{\wind}{\operatorname{wind}}

\newcommand{\eps}{\varepsilon}

\DeclareMathOperator{\Rea}{Re}

\title[Regularization of global surfaces of section for Reeb flows]
{Regularization of global surfaces of section for Reeb flows:
criteria, obstructions and applications}
\author{Lei Liu}
\address{School of Mathematics, Shandong University, China}
\email{liulei30@email.sdu.edu.cn}
\author{Pedro A. S. Salom\~ao}
\address{Shenzhen International Center for Mathematics, SUSTech, China}
\email{psalomao@sustech.edu.cn}
\date{November 9, 2026}

\begin{document}
\begin{abstract}
We study the regularization of global surfaces of section for three-dimensional Reeb flows. Near the binding, the area form degenerates and the return map may not extend smoothly. We give criteria for simultaneously removing the degeneracy of the area form and of the return map, allowing, when necessary, a modification of the section in an arbitrarily small neighborhood of the binding. These criteria are given in terms of the relative rotation number and the germ of the transverse Poincar\'e map at the binding. We also discuss lower regularity regularizations at resonant bindings and construct examples for which no regularization is possible, even after modifying the section near the binding. As an application, for disk-like global surfaces of section on the tight three-sphere we obtain a winding interval for periodic orbits and a quadratic lower bound for the growth of prime periodic Reeb trajectories under a natural condition on the contact volume and the rotation number of the binding.
\end{abstract}
\maketitle
\tableofcontents

\section{Introduction}\label{sec:introduction}
Let $(M,\alpha)$ be a closed contact three-manifold and let $R$ be the Reeb vector field of $\alpha$. Suppose that the Reeb flow admits a global surface of section $\Sigma\subset M$, with boundary given by periodic Reeb orbits. Its interior is transverse to the flow, and the first-return map
\[
\psi:\operatorname{Int}\Sigma\longrightarrow \operatorname{Int}\Sigma
\]
preserves the two-form $\omega=d\alpha|_{\Sigma}$. This form is symplectic on the interior of $\Sigma$, but degenerates at the boundary. The corresponding return time may also fail to extend smoothly to the boundary.

A longstanding problem in the study of global surfaces of section is to understand when one can choose a different smooth structure near the binding, possibly after modifying $\Sigma$ in an arbitrarily small neighborhood of its boundary, so that $\omega$ extends as a nondegenerate area form and the first-return map extends smoothly. In this paper, we address this problem by establishing regularization criteria and constructing examples where such regularizations are obstructed.

A concrete motivation comes from our previous work on the spatial
isosceles three-body problem. In~\cite{HLOYS2025}, the Euler orbit
and a symmetric brake orbit form a Hopf link bounding an open book
with annulus-like global surfaces of section. Also,
the Euler orbit bounds an open book with disk-like global
surfaces of section on compact subcritical energy levels.
The Hamiltonian is invariant under the symplectic involution
$
(p_r,p_z,r,z)\longmapsto(p_r,-p_z,r,-z),
$
which fixes the Euler orbit pointwise and acts as $-\id$ on its
transverse $(p_z,z)$-plane. As exploited in~\cite{HLOQS2026},
this symmetry imposes parity on the transverse dynamics and the
return times, allowing a smooth regularization of the disk return
maps by a quadratic change of the radial coordinate. The present
paper isolates this mechanism from the special symmetries of the
isosceles problem: formal central symmetry of the transverse
Poincar\'e germ is sufficient for smooth quadratic regularization.

Related constructions and classifications of global surfaces of section appear in the works of Albers, Geiges and Zehmisch. In~\cite{AGZ2022}, they use contact cuts to realize suitable Hamiltonian diffeomorphisms
of compact surfaces as return maps of Reeb flows, including irrational
disk pseudorotations on the three-sphere. In~\cite{AGZ2023}, they
classify global surfaces of section of the standard Hopf Reeb flow on the three-sphere whose boundary components are positively oriented by the flow. Our focus is different: for a given global surface of section, we investigate regularity at its boundary.

A complementary perspective is provided by Hryniewicz~\cite{Hryniewicz2020},
who refined Schwartzman--Fried--Sullivan theory by giving sufficient conditions, in terms of binding rotation numbers and intersection numbers with invariant measures, for a prescribed link and homology class to support a transverse open book of global surfaces of section. This
positive-cohomology viewpoint is particularly relevant to the
globalization argument in Section~\ref{sec:global}. Here we also address the separate question of regularizing the page area forms, return maps, and Reeb hitting times at the binding.

Let $\gamma$ be a binding orbit and choose a family of small disks $D_v$ transverse to the Reeb flow along $\gamma$, where $v\in\R/\Z$ parametrizes the orbit. On each disk choose Darboux coordinates
\[
z=x+iy=\rho e^{i\theta},
\qquad
d\alpha|_{D_v}=dx\wedge dy
=\rho\,d\rho\wedge d\theta
=\frac12\,d(\rho^2)\wedge d\theta.
\]
The transverse symplectic form therefore singles out the quadratic radial variable $\ell=\rho^2$. This does not, by itself, regularize the area form on the global section, since the latter also depends on how the page sits relative to the transverse disks.

The Reeb flow determines transverse maps
\[
\psi_v:D_0\longrightarrow D_v,\qquad \psi_0=\id,
\]
whose monodromy after one complete turn around the binding is the transverse Poincar\'e germ
$
\psi_1=P_\gamma.
$
If, for instance, an adapted page is locally given by $\theta=0$, its successive returns occur whenever the transverse evolution described by $\psi_v$ crosses $\theta=0$ again. Several such crossings may occur before $v$ reaches $1$ when the rotation number of $\gamma$ relative to the page is large. Thus the page return map and $P_\gamma$ describe the same local Reeb dynamics in different ways: the former records successive crossings of the page, whereas the latter records the full transverse monodromy after one period of the binding.

At first sight, the endpoint $P_\gamma=\psi_1$ should not contain enough information to decide whether the page return can be regularized, since this return depends on the whole transverse isotopy $\{\psi_v\}$. The key point is that, for the regularization problem, this isotopy may be replaced by a better one through a periodic family of transverse coordinate changes. After putting $P_\gamma$ in a suitable symplectic normal form, we choose an isotopy $\widehat\psi_v$ from the identity to the same Poincar\'e germ, in the same lifted rotation class, and with controlled parity at every intermediate time. Its generating Hamiltonian then has only even transverse jets, while the nonzero relative rotation allows its linear part to be chosen with the sign required for transversality. Since the original and adapted isotopies have the same monodromy, their difference is periodic in $v$ and defines a genuine tubular change of coordinates.

In these adapted coordinates, the contact form takes the form
\[
\alpha=f(v,z)\,dv+\lambda_0,
\qquad
\lambda_0=\frac12\rho^2\,d\theta,
\]
and hence
$
d\alpha=df\wedge dv+\rho\,d\rho\wedge d\theta.
$
For the angular page $\theta=0$, the second term vanishes upon restriction and its area form is
\[
d\alpha|_{\Sigma}
=
\partial_\rho f(v,\rho,0)\,d\rho\wedge dv.
\]
The parity obtained from the adapted transverse isotopy gives
\[
f(v,\rho e^{i\theta})
=
T+a_2(v,\theta)\rho^2+\text{higher even-order terms}.
\]
Consequently, after setting $\ell=\rho^2$,
\[
d\alpha|_{\Sigma}
=
\partial_\ell\widehat f(v,\ell,0)\,d\ell\wedge dv,
\qquad
\widehat f(v,\ell,\theta)
=
f(v,\sqrt{\ell}\,e^{i\theta}),
\]
which extends smoothly and is nondegenerate at $\ell=0$. The same parity ensures that the full local Reeb dynamics are smooth in the new variable. Thus the Poincar\'e germ determines whether the quadratic change suggested by the transverse Darboux geometry also regularizes the area form and the return dynamics on the page, while the relative rotation number provides the lifted class and the transversality $\partial_\ell\widehat f \neq 0$ at the new boundary.

The preceding discussion suggests a natural condition for regularization. If, in suitable symplectic coordinates on a transverse disk, the Poincar\'e map at a binding orbit is odd, then one may choose the transverse isotopy with the same parity. Its generating Hamiltonian is consequently even in the transverse variables, which is precisely the structure needed for the quadratic change $\ell=\rho^2$ to regularize the page area form and the return dynamics. These are precisely the conditions found in \cite{HLOQS2026}. More generally, one may ask that, after a smooth symplectic change of coordinates on a transverse disk, the Poincar\'e germ itself become odd. Our results require a weaker condition: if $\widehat P_\gamma$ denotes the full formal Taylor series of the Poincar\'e germ, it is enough that there exists a formal symplectic change of coordinates $\widehat\chi$ such that the formally conjugated series
$
\widehat\chi^{-1}\circ\widehat P_\gamma\circ\widehat\chi
$
contains only odd homogeneous terms. No convergence of $\widehat\chi$ is required. We refer to this property as \emph{formal central symmetry}. In particular, this condition is automatically satisfied for nonresonant elliptic bindings, since formal Birkhoff normal form conjugates the Poincar\'e germ to \(z\mapsto e^{i\Omega(|z|^2)}z\), which is odd, and also for hyperbolic bindings, since their formal symplectic normal form is also odd. Thus, in these cases, the only additional local condition needed for quadratic regularization is the nonvanishing of the rotation number relative to the page.

For a resonant elliptic binding, one must instead examine the resonant Birkhoff expansion: the first even term that cannot be removed by formal symplectic conjugacy determines the maximal regularity of a quadratic regularization at that binding. We will also exhibit an explicit resonant example for which no $C^2$ page regularization is possible, even after modifying the global section arbitrarily close to the binding.

We therefore consider two related but distinct regularization problems. The first concerns an entire transverse open book: one asks for a single regularized smooth structure in which the whole family of pages, their area forms and the hitting maps extend smoothly to the binding. The second concerns only one given global surface of section and its first-return map. The latter problem is more flexible, since the smooth-up-to-the-boundary structure may be adapted to a single page without being compatible with a smooth regularization of the surrounding family of pages. Thus, a global surface of section may admit a page regularization even when the corresponding open-book regularization is unavailable. The results below address both problems and specify the additional conditions required to regularize the full open book.

\subsection{The setting} Let $(M,\alpha)$ be a smooth closed connected contact three-manifold. Its Reeb vector field $R$ is determined by $\alpha(R)=1$ and $\iota_Rd\alpha=0$. We denote its flow by $\varphi^t,t\in \R$, and its contact structure by $\xi=\ker\alpha$.

\begin{defi}[Global surfaces of section]\label{def:gss}
A global surface of section is a compact connected smooth embedded surface $\Sigma\subset M$ whose boundary $B$ is a nonempty union of distinct simple periodic Reeb orbits, whose interior is transverse to $R$, and such that every trajectory in $M\setminus B$ meets $\Int\Sigma$ in both time directions. We orient $\Sigma$ by $d\alpha$ and write its first-return map as
$
\psi(x)=\varphi^{\tau(x)}(x)
$ for a return time $\tau: \Int \Sigma \to (0,+\infty)$.
\end{defi}

Let $\gamma\subset B$ have prime period $T>0$. The intersection $T\Sigma\cap\xi$ along $\gamma$ has a nonzero inward section $V$. After normalization, complete it to a symplectic frame $(V,JV)$, where $J:\xi|_\gamma\to\xi|_\gamma$ is a complex structure compatible with $d\alpha|_\xi$. If $\eta$ is a nonzero solution of the transverse linearized equation, let $\Theta_\eta(t)$ be a continuous argument in this frame. The rotation number of $\gamma$ relative to the page is given by
\begin{equation}\label{eq:relative-rotation}
 \sigma_\gamma=\rot_\Sigma(\gamma)
 =\lim_{n\to\infty}\frac{\Theta_\eta(nT)-\Theta_\eta(0)}{2\pi n}.
\end{equation}
It is independent of $J$ and $\eta(0)$. Let $\eps_\gamma=1$ if the boundary orientation induced by $d\alpha|_\Sigma$ agrees with the Reeb orientation, and $\eps_\gamma=-1$ otherwise. Then
\begin{equation}\label{eq:sign-rotation}
 \eps_\gamma\sigma_\gamma\geq0.
\end{equation}
Indeed, in polar coordinates adapted to the page, where the page is $\theta=0$, interior transversality implies that the limiting angular velocity in this direction has sign $\eps_\gamma$, or vanishes. Solutions of the boundary linearized equation cannot cross this direction with the opposite sign. Its rotation number therefore cannot have the opposite sign.

The real blow-up replaces each point of $B$ by its circle of oriented transverse directions. We denote the resulting compact manifold by $M_B$ and the lifted Reeb vector field by $\overline R$. Along its boundary, the flow of $\overline R$ is the linearized transverse flow. If the proper lift of a page meets this boundary flow transversely and every boundary trajectory returns to the lifted page boundary, its return map and return time extend smoothly to the boundary in the original page smooth structure. The page area form may nevertheless degenerate there; see~\cite{Edtmair2024}.

The boundary transversality considered here is closely related to the
notion of a $\partial$-strong global surface of section, introduced by
Florio and Hryniewicz~\cite{FlorioHryniewicz2025} and used, for instance,
by Edtmair~\cite{Edtmair2024}. A global surface of section is
$\partial$-strong if its proper lift to the real blow-up is a global
surface of section for the lifted flow. In particular, a smooth
transverse page fibration $\Phi:M_B\to\R/\Z$ satisfying
$d\Phi(\overline R)>0$ up to the boundary has $\partial$-strong fibers.
This condition ensures smooth extension of the return maps and return
times in the original blow-up structure, but does not remove the
degeneracy of the page area forms. The latter is the additional
regularization problem addressed in this paper.

\begin{defi}[Page regularization]\label{def:page-regularization}
Let $\Sigma$ be a global surface of section with binding $B=\partial\Sigma$. Given a neighborhood $U$ of $B$ in $M$, a \emph{smooth page regularization with modification supported in $U$} consists of a global surface of section $\Sigma_U$ and a compact smooth surface $\widehat\Sigma$ such that:

\begin{enumerate}
\item $\partial\Sigma_U=B$, the page $\Sigma_U$ has the same binding framing as $\Sigma$, and
$
\Sigma_U=\Sigma
$
outside $U$;

\item there is a homeomorphism
$
\kappa:\widehat\Sigma\longrightarrow\Sigma_U,
$
restricting to diffeomorphisms on the interiors and on the boundaries, such that
$
\kappa^*(d\alpha|_{\Sigma_U})
$
extends to a smooth nonvanishing area form on $\widehat\Sigma$, and
$
\kappa^{-1} \circ \psi_U \circ \kappa
$
extends to a smooth diffeomorphism of $\widehat\Sigma$, where $\psi_U$ is the first-return map on $\Sigma_U$.
\end{enumerate}
No differentiability of $\kappa$ across the boundary is imposed. We say that $\Sigma$ is \emph{smoothly page-regularizable} if such a regularization exists for every neighborhood $U$ of $B$. If one may take $\Sigma_U=\Sigma$, we say that the given page is \emph{smoothly regularizable without modifying the page}. The corresponding $C^k$ notions require a $C^k$ nonvanishing area form and a $C^k$ return diffeomorphism.
\end{defi}

A \emph{transverse page family} is a fibration $\Phi:M\setminus B\to\R/\Z$ with connected fibers, positively transverse to $R$, whose closures are smooth global surfaces of section and vary smoothly on $M_B$. We call it a signed open book when, near each binding, it satisfies
$
\Phi(v,\rho e^{i\theta})
=\frac{\eps_\gamma\theta}{2\pi}
$
in tubular coordinates smooth across the core.

\begin{defi}[Open book and quadratic regularization]
\label{def:open-book-regularization}
Let $\Phi:M\setminus B\to\R/\Z$ be a transverse page family with binding $B$, and let $k\geq1$ or $k=\infty$. Given a neighborhood $U$ of $B$, a \emph{$C^k$ open book regularization with modification supported in $U$} consists of a transverse page family $\Phi_U:M\setminus B\to\R/\Z$, agreeing with $\Phi$ outside $U$ and having the same binding and binding framings, together with a new smooth structure $\widehat M_B$ on the topological real blow-up $M_B$, agreeing with the original smooth structure on its interior $M\setminus B$, such that the following properties hold:
\begin{itemize}
\item[(i)] near every boundary  orbit $\gamma$, the new smooth structure admits coordinates
$
(v,\ell,\theta)\in\R/\Z\times[0,\delta)\times\R/(2\pi\Z)
$
in which $\partial\widehat M_B=\{\ell=0\}$ and
$
\widehat\Phi_U(v,\ell,\theta)
=\frac{\eps_\gamma\theta}{2\pi}.
$
In particular, the regularized pages are the surfaces $\{\theta=2\pi\eps_\gamma s\}, s\in \R / \Z$.

\item[(ii)] the two-form $d\alpha$ on the interior extends with class $C^k$ to $\widehat M_B$, its restriction to every regularized page is nonvanishing up to the boundary, and a positive reparametrization of the Reeb vector field extends with class $C^k$ to a nowhere vanishing vector field tangent to $\partial\widehat M_B$ and transverse to the regularized pages. In particular, the hitting maps between pages extend to the boundary with class $C^k$ and preserve the regularized page area forms.
\end{itemize}

We say that $\Phi$ is \emph{$C^k$ open-book regularizable} if such a regularization exists for every neighborhood $U$ of $B$. An open book regularization is called \emph{quadratic} if the regularized coordinates $(v,\ell,\theta)$ near every binding are induced by smooth tubular coordinates $(v,z)$ in the original manifold, extending across the binding, with
\[
z=x+iy=\rho e^{i\theta}, \qquad \ell=\rho^2,
\qquad
d\alpha|_{\{v\}\times\D_\delta}=dx\wedge dy,
\]
If the original Reeb vector field itself extends, rather than only a positive reparametrization of it, we say that the regularization \emph{preserves Reeb time.}
\end{defi}

In conclusion, an open book regularization requires only that the transition maps in the coordinates $(v,\ell,\theta)$ be smooth. In the quadratic case, the regularized coordinates arise from the original smooth transverse Darboux coordinates by specific substitution $\ell=\rho^2$. Hence, a quadratic regularization is more rigid than an open book regularization, and the distinction concerns the full ambient smooth structure near the boundary, not just the choice of a radial variable.

%\begin{rem}
%A general open book regularization changes the smooth structure of the real blow-up near its boundary: the full coordinate system $(v,\ell,\theta)$ is smooth only with respect to this new structure. A quadratic regularization is more rigid because these coordinates must arise from smooth coordinates $(v,z)$ across the original binding, with $z=\rho e^{i\theta}$ Darboux on the transverse disks and $\ell=\rho^2$. Hence the distinction concerns the full ambient smooth structure near the boundary, not just the choice of a radial variable.
%\end{rem}

\subsection{Main results}
Let $P_\gamma$ denote the transverse Poincar\'e germ at a binding orbit $\gamma$, written in Darboux coordinates centered at its fixed point. Thus $P_\gamma^*\omega_0=\omega_0$, where $\omega_0=dx\wedge dy=d\alpha|_D$ on a transverse disk $D$.

\subsubsection{The basic quadratic regularization mechanism}

We first describe the simplest situation, in which no formal normal-form argument is needed. It already contains the main mechanism behind quadratic regularization.

\begin{thm}\label{thm:odd-local}
Let $\gamma$ be a boundary orbit of a global surface of section $\Sigma$, and assume that its rotation number $\sigma_\gamma$ relative to the page is nonzero. Suppose that, after a smooth symplectic change of Darboux coordinates on a transverse disk, the Poincar\'e germ $P_\gamma$ is odd, i.e.,
$P_\gamma(-z)=-P_\gamma(z).$
Then there are smooth tubular Darboux coordinates $(v,z)$ in the page framing in which
\[
\alpha=f(v,z)\,dv+\lambda_0,
\qquad
\lambda_0=\tfrac12(x\,dy-y\,dx),
\]
where $f(v,-z)=f(v,z)$ and
$
-\eps_\gamma D_z^2f(v,0)>0.
$
Consequently, after the quadratic change $\ell=\rho^2$, $z=\rho e^{i\theta}$, the contact form, its exterior derivative and the original Reeb vector field extend smoothly to $\ell=0$. The angular pages $\eps_\gamma\theta=2\pi s, s\in \R/ \Z,$ have nonvanishing area form up to the boundary, and their local return maps extend smoothly.
\end{thm}

The point of this theorem is that oddness of the transverse dynamics produces evenness of its generating Hamiltonian. Indeed, one can choose an isotopy from the identity to $P_\gamma$, in the prescribed lifted rotation class, which is odd at every intermediate time. Its normalized Hamiltonian is then even in the transverse variables. In the resulting tubular coordinates, the same is true of $f$, and hence $f(v,\sqrt{\ell}e^{i\theta})$ is smooth in $\ell$. The nonzero relative rotation allows the linear part of the isotopy to be chosen with the sign that makes the angular pages transverse at the new boundary.

A class of examples of oddness is the presence of a strict contact involution locally defined near the binding, that is, fixes the binding and acts as $-\mathrm{id}$ on the contact planes, such as the example of the spatial isosceles three-body problem in~\cite{HLOYS2025}. However, the exact oddness of the smooth Poincar\'e germ is much stronger than necessary.

\subsubsection{Formal central symmetry}
Let $\widehat P_\gamma=j^\infty_0P_\gamma$ denote the full formal Taylor series of the smooth Poincar\'e germ $P_\gamma$ at the fixed point. We write
$
\omega_0=dx\wedge dy
$
for the standard symplectic form on the transverse plane. By a \emph{formal symplectic change of coordinates} we mean an invertible formal power series
$$
\widehat\chi(z)=Az+\sum_{j\geq2}\chi_j(z),
\qquad A\in\Sp(2,\R),
$$
where each $\chi_j:\R^2\to\R^2$ is a homogeneous polynomial map of degree $j$, and which preserves $\omega_0$ formally. More precisely, the formal pullback
$
\widehat\chi^*\omega_0
$
is obtained by substituting the formal derivatives of $\widehat\chi$ into $dx\wedge dy$, and the condition
$
\widehat\chi^*\omega_0=\omega_0
$
means that the equality holds at every homogeneous degree. Equivalently, writing $D\widehat\chi$ for the formal Jacobian matrix, one has
$
(D\widehat\chi)^T J_0D\widehat\chi=J_0
$
as an identity of formal power series, where
$$
J_0=
\begin{pmatrix}
0&-1\\
1&0
\end{pmatrix}.
$$
In dimension two, this is equivalent to requiring $\det D\widehat\chi=1$ as a formal power series. Thus the linear term $A$ is symplectic, while the higher homogeneous terms $\chi_j$ satisfy the corresponding symplectic relations order by order. No convergence of the series $\sum_{j\geq2}\chi_j$ is assumed.

\begin{defi}[Formal central symmetry]\label{def:formal}
A binding orbit $\gamma$ is \emph{formally centrally symmetric} if there exists a formal symplectic change of coordinates $\widehat\chi$ such that
$
\widehat Q=
\widehat\chi^{-1}\circ\widehat P_\gamma\circ\widehat\chi
$
is odd as a formal power series, that is,
$
\widehat Q(-z)=-\widehat Q(z).
$
Equivalently, every even homogeneous term in the formal Taylor series of $\widehat Q$ vanishes.
\end{defi}

The formal change of coordinates need not converge. Nevertheless, the symplectic Borel realization proved below produces a smooth local symplectomorphism $\chi$ having $\widehat\chi$ as its infinite jet. The actual smooth conjugated germ $Q=\chi^{-1}\circ P_\gamma\circ\chi$ then satisfies $Q(-z)+Q(z)$ flat at the origin. Thus the smooth germ need not be exactly odd. Only its full Taylor series is required to be odd.

The following theorem addresses quadratic regularization under the weaker hypothesis of formal central symmetry.

\begin{thm}\label{thm:formal-local}
Let $\gamma$ be a boundary orbit of a global surface of section and suppose that $\sigma_\gamma\neq0$. If $\gamma$ is formally centrally symmetric, then there are smooth tubular Darboux coordinates in the page framing such that
$
\alpha=f(v,z)\,dv+\lambda_0,
$
where all odd transverse Taylor coefficients of $f$ vanish and $-\eps_\gamma D_z^2f(v,0)>0$. Hence $\ell=\rho^2$ gives a smooth local quadratic regularization at $\gamma$.
\end{thm}

In these coordinates $f$ need not be exactly even: its odd part may be flat. This causes no loss of regularity after the substitution $\rho=\sqrt{\ell}$. Thus quadratic regularization depends only on the formal transverse dynamics, rather than on an exactly symmetric smooth representative.

Formal central symmetry is automatic in several important cases. The formal Birkhoff normal form makes an irrational elliptic germ conjugate to $z\mapsto e^{i\Omega(|z|^2)}z$, which is odd. The formal symplectic normal form of a hyperbolic germ is also odd. The same is true for a semisimple elliptic germ whose multiplier has exact even order. More precisely, for an elliptic binding, write the eigenvalues of $DP_\gamma(0)$ as $e^{\pm2\pi i\nu}$. Recall that the elliptic linearization is \emph{semisimple} when $DP_\gamma(0)$ is diagonalizable over $\C$. Equivalently, in dimension two, it is symplectically conjugate to a rotation. In particular, when the multiplier is $-1$, this excludes the nontrivial Jordan block.

\begin{cor}\label{cor}
A binding orbit $\gamma$ is formally centrally symmetric in each of the following cases:
\begin{enumerate}
\item $\gamma$ is irrational elliptic, that is, $\nu\notin\Q$;
\item $\gamma$ is semisimple elliptic and $e^{2\pi i\nu}$ has exact even order. Equivalently, $\nu=p/n$ in lowest terms with $n$ even;
\item $\gamma$ is hyperbolic.
\end{enumerate}
Consequently, if in addition the page-relative rotation number is nonzero, Theorem~\ref{thm:formal-local} applies and $\gamma$ admits a smooth local quadratic regularization.
\end{cor}
Indeed, in the irrational elliptic case, formal Birkhoff normalization gives
$
N(z)=e^{i\Omega(|z|^2)}z,
$
which is odd. If the multiplier has exact order $n$, resonant normalization leaves only monomials $z^a\bar z^b$ satisfying
$
a-b\equiv1\pmod n.
$
When $n$ is even, this relation forces $a+b$ to be odd, so the resulting formal normal form is odd. Finally, in the hyperbolic case, the formal symplectic Birkhoff-Moser normal form is
$
N(x,y)=\bigl(xU(xy),y/U(xy)\bigr),
$
which is again odd.

Another example of formal central symmetry is introduced in Section \ref{subsec:formal-strict-contact-involutions}, namely the formal strict contact involution. It generalizes the strict contact involutions to a class of formal involutions near a periodic orbit.
\begin{cor}\label{cor:strict-contact-involution}
A periodic orbit admitting a formal strict contact involution which fixes it pointwise and acts by $-\id$ on its contact plane is formally centrally symmetric.
\end{cor}

\subsubsection{A single global section beyond formal central symmetry}

Formal central symmetry is the natural condition for quadratic regularization, but it is not necessary for the more flexible problem of regularizing a single global surface of section. At a resonant elliptic binding, even terms may remain in every formal symplectic normal form and obstruct the quadratic change $\ell=\rho^2$. Nevertheless, the dynamics may still admit a different regularization adapted to the resonant normal form.

We first describe the formal object that enters the criterion. Suppose that the page-relative rotation is $\nu=p/n>0$, with $p$ and $n$ relatively prime, and let $\widehat P_\gamma$ denote the full Taylor series of the Poincar\'e germ. After a formal symplectic change of coordinates, write the resulting formal map as $\widehat Q$. Its linear part is the rotation $R_{2\pi\nu}$. Factoring out this rotation gives the formal symplectic map
\[
\widehat F=R_{-2\pi\nu}\circ\widehat Q,
\]
which is tangent to the identity. Its formal logarithm is a formal Hamiltonian vector field. Hence, one can write
\[
\widehat F=\exp(2\pi X_{\widehat K})
\]
for a formal Hamiltonian $\widehat K$, defined up to an additive constant, which we normalize to have zero constant term. In resonant normal form, $\widehat K$ may be chosen invariant under the finite rotation $R_{2\pi/n}$, that is, $\widehat K\circ R_{2\pi/n}=\widehat K$. The regularization criterion below is determined by the first nonzero homogeneous term in the formal expansion
\[
\widehat K=K_r+K_{r+1}+\cdots,
\]
where each $K_j$ is a real homogeneous polynomial of degree $j$.

\begin{thm}\label{gen:thm:definite}
Let $\Sigma$ be a global surface of section and let
$\gamma\subset\partial\Sigma$ have positive page-relative rotation $\nu=p/n$, where $p,n>0$ are relatively prime. Suppose that, after a formal symplectic conjugacy, the Poincar\'e germ has the normal form
\[
\widehat P_\gamma= R_{2\pi\nu}\circ\exp(2\pi X_{\widehat K}), \qquad
\widehat K\circ R_{2\pi/n}=\widehat K,
\]
where $\widehat K=K_{2m}+O(|z|^{2m+1})$, with $m\geq2$. Assume that $K_{2m}$ is definite, namely,
either $K_{2m}(z)>0$ for all $z\neq0$ or $K_{2m}(z)<0$ for all $z\neq0$. Then, for every neighborhood of $\gamma$, the
section can be modified inside that neighborhood, without changing its binding or framing, so that its area form and first-return map admit smooth
regularizations near $\gamma$. If the same assumptions hold at every boundary component, $\Sigma$ is smoothly page-regularizable.
\end{thm}
Thus, it is not the presence of a nonzero linear twist coefficient that controls this more flexible regularization. What matters is the first nonzero homogeneous term of the resonant Hamiltonian after removing the linear rotation. The simplest situation occurs when the leading Hamiltonian is radial.
\begin{cor}\label{thm:page-regularization}
Let $I=|z|^2/2$.
Under the hypotheses of Theorem~\ref{gen:thm:definite}, suppose that $n\geq3$ and that
\[
\widehat K=aI^m+O(|z|^{2m+1}),
\qquad a\neq0,\quad m\geq2.
\]
Then $\Sigma$ admits the regularization described in Theorem~\ref{gen:thm:definite}.
\end{cor}

The proof of Theorem \ref{gen:thm:definite} uses an action-angle construction. It also applies to the transverse open books, provided the pages remain transverse to the lifted Reeb flow along the boundary of the real blow-up. In this case, the modifications can be performed jointly in the page parameter, giving a smooth open book regularization. If a lower-degree resonant term is present, it may cause an indefinite leading Hamiltonian, and the action-angle construction does not apply.

Section~\ref{sec:fifth-example} introduces a disk-like global surface of section on the tight $S^3$ with a fifth-order resonant binding for which
\[
P(z)=e^{2\pi i/5}
\bigl(z+2\pi ia|z|^2z+2\pi i\eps\bar z^4+O(|z|^5)\bigr).
\]
The quartic resonant term cannot be removed by formal symplectic conjugacy. Nevertheless, the associated Hamiltonian has a definite leading term, and after an arbitrarily small neighborhood modification the page admits a smooth regularization.

At the opposite extreme, Section~\ref{sec:cubic-obstruction} gives a cubic-resonant example with local contact form
\[
\alpha_\eps=
\bigl(C-\tfrac13I-\tfrac\eps3\Rea(e^{-it}z^3)\bigr)dt
+I\,d\theta,\qquad C,\eps>0,
\]
for which no modification with the same binding framing admits even a $C^2$ page regularization. The obstruction is dynamical: a $C^2$ area-preserving return map fixing a boundary arc has a set of area at least $c/N$ that remains in a fixed collar for $N$ iterates, whereas in the cubic model the corresponding area is at most $C/N^2$.

Thus failure of formal central symmetry does not by itself decide page regularizability: some resonances can be regularized after adapting the section, while others give genuine obstructions.

\subsubsection{Quadratic regularization of an entire open book}
Return to the more rigid problem of regularizing a whole angular page family by the quadratic transverse variable $\ell=\rho^2$. For this problem, the formal condition above is actually both sufficient and necessary. Consequently, the previous example of fifth-order resonance admits no smooth quadratic regularization.

\begin{thm}[Smooth quadratic regularization]\label{thm:main}
Let $\Sigma$ be a global surface of section on $(M,\alpha)$. There exists a signed open book in the section class of $\Sigma$, with binding $B=\partial\Sigma$, admitting a smooth quadratic regularization if and only if every binding orbit has nonzero rotation number relative to the page and is formally centrally symmetric. The new pages have the same genus and number of boundary components as $\Sigma$.
\end{thm}

Here the section class is the integral cohomology class on $M\setminus B$ dual to $\Sigma$. The theorem allows a new choice of pages in that class, including a change of their tangent directions along $B$. If an initial transverse open book representing this class extends to a smooth fibration $\Phi:M_B\to\R/\Z$ with $d\Phi(\overline R)>0$ also on $\partial M_B$, the fibration may be left unchanged outside arbitrarily prescribed binding neighborhoods.

The construction actually gives more than required by the definition: the original contact form and Reeb parametrization may be preserved, and the area forms, hitting maps and hitting times extend smoothly and jointly in the page parameter.

\begin{cor}\label{cor:FCS-bindings}
Assume that the relative rotation is nonzero at every binding. The criterion of Theorem~\ref{thm:main} applies when each binding is hyperbolic, irrational elliptic, semisimple elliptic with multiplier of exact even order, or admits a formal strict contact involution fixing the orbit pointwise and acting by $-\id$ on its contact plane.
\end{cor}

Suppose the Reeb flow is nondegenerate, that is, all the periodic Reeb orbits are nondegenerate. Since the page-relative rotation number of a global surface of section is naturally nonzero, the previous corollary leads to a general result for the Reeb flows.
\begin{cor}\label{cor: nondegenerate}
If the Reeb flow on $(M,\alpha)$ is nondegenerate, then all global surfaces of section admit a smooth quadratic regularization.
\end{cor}

Indeed, to see that the relative rotation is nonzero, let
$\gamma$ be a boundary orbit of a global surface of
section $\Sigma$. Suppose that $\sigma_\gamma=0$.
Since the Reeb flow is nondegenerate, $\gamma$ must
be positive hyperbolic. Its stable eigendirection
has zero winding in the page framing. Consider a
trajectory in the stable manifold converging to
$\gamma$ in forward time. Its transverse direction
approaches the stable eigendirection, so its lifted
angular coordinate relative to the page remains
bounded. On the other hand, every intersection
with the interior of $\Sigma$ has the same sign.
Consequently, this trajectory can intersect
$\Sigma$ only finitely many times. This contradicts
the global surface of section property. Therefore
$\sigma_\gamma\neq 0$ at every binding component.
The conclusion now follows from Corollary~1.12.

\subsubsection{Finite regularity}
The smooth criterion has a finite-order version. For this purpose we only need to eliminate finitely many even terms.

\begin{defi}[$k$-central symmetry]\label{def:k-central}
Let $k\geq1$. A binding orbit $\gamma$ is \emph{$k$-centrally symmetric} if there exists a formal symplectic change of coordinates $\widehat\chi$ such that the even homogeneous terms of degrees $2,4,\ldots,2k$ in
$
\widehat\chi^{-1}\circ\widehat P_\gamma\circ\widehat\chi
$
vanish. Equivalently, after a smooth symplectic realization of the corresponding finite jet, the conjugated germ $N$ can be chosen so that
$
N(-z)+N(z)=O(|z|^{2k+2}).
$
\end{defi}

\begin{thm}[$C^k$ quadratic regularization]\label{thm:finite}
Let $\Sigma$ be a global surface of section. There exists a signed open book in the section class of $\Sigma$ admitting a $C^k$ quadratic regularization if and only if every binding has nonzero relative rotation and is $k$-centrally symmetric.
\end{thm}

The construction gives a $C^{k+1}$ pulled-back contact form and $C^k$ extensions of its exterior derivative, the original Reeb vector field, the hitting maps and the return times. Especially, this criterion makes the effect of elliptic odd resonances explicit. At an odd resonance of exact order $2m+1\geq3$, the first possible even resonant term of the Poincar\'e map has degree $2m$.

\begin{cor}[Odd resonances]\label{cor:odd-resonance}
Let $\gamma$ be a semisimple elliptic binding with multiplier of exact odd order $2m+1\geq3$ and nonzero relative rotation. Then there is a formal symplectic normal form with no even terms below degree $2m$. Consequently, there is a local $C^k$ quadratic regularization near $\gamma$ for every $1\leq k\leq m-1$.
\end{cor}

If the degree-$2m$ term gives a nonzero obstruction modulo formal symplectic conjugacy, then no $C^m$ quadratic regularization exists. More generally, at a resonant elliptic binding, the first nonremovable even term in the resonant Birkhoff expansion determines the maximal regularity allowed by quadratic regularization. As the examples above show, this obstruction need not prevent a more flexible page regularization.

\subsection{Idea of the proofs}
For the sufficiency part of Theorems~\ref{thm:main} and~\ref{thm:finite}, we first put the original contact form in a tubular neighborhood of a binding into  $\alpha=f\,dv+\lambda_0$. Then we use a symplectic version of the Borel realization theorem to make the transverse jets of $f$ even up to a certain order. Then we isotope the linear part so that its transverse Hessian becomes definite with the correct sign. The substitution $\ell=\rho^2$ then makes the contact form $C^{k+1}$ and its two-form and Reeb vector field $C^k$. An averaging argument extends the argument to a global open book. Ordinary smooth dependence of the flow gives the hitting maps and times. For necessity, the coefficient of $d\ell\wedge dv$ in $d\alpha$ forces the odd transverse terms of $f$ of degrees $3,5,\ldots,2k+1$ to vanish. These are precisely the even terms of degrees $2,4,\ldots,2k$ in the transverse Hamiltonian vector field. The Poincar\'e germ is then $k$-centrally symmetric. The same argument in every order proves the smooth assertion.

For the criterion of page regularization in Theorem \ref{gen:thm:definite}, we realize the formal resonant Hamiltonian by a smooth Hamiltonian invariant under $R_{2\pi/n}$. Then write the difference from the actual Poincar\'e germ as a flat time-dependent Hamiltonian. This leads to a desired contact model along the binding, for which we can provide a local regularization using an action-angle construction. Finally, a patching argument gives a smooth regularization of the entire section.

\subsection{AI disclosure}
The original motivation for this project was to establish a regularization criterion based on the methods developed in our previous work on the spatial isosceles three-body problem \cite{HLOQS2026}. During the development of the project, discussions with an AI language model suggested using Borel's realization theorem to replace smooth central symmetry with the more general condition of formal central symmetry. This observation substantially broadened our original approaches. AI assistance was also used in the development and refinement of the mathematical exposition, including discussions of proofs and their presentation. All mathematical statements and arguments have been carefully reviewed by the authors, who assume full responsibility for the accuracy and content of the manuscript.

\section{A contact tubular local model}\label{sec:local}

Let $(M,\alpha)$ be a three-dimensional contact manifold, and let $\gamma$ be a periodic orbit of the Reeb vector field
$R_\alpha$. Choose a small embedded disk $D$ transverse to $R_\alpha$ at a point $p\in\gamma$. The restriction
$d\alpha|_D$ is an area form, and the Reeb flow defines a local Poincar\'e return map
$
P:(D_0\subset D,p)\longrightarrow(D,p)
$
preserving this area form. By Darboux's theorem, we may choose local coordinates
$(x,y)$ centered at $p$ such that
$
d\alpha|_D=dx\wedge dy.
$
Thus $P$ is a germ of a symplectic diffeomorphism fixing the origin. Different choices of transverse disks and Darboux coordinates give symplectically conjugate germs. Hence, the conditions in Definition \ref{def:formal} are independent of these choices.

We shall use the conventions
\[
\omega_0=dx\wedge dy,\qquad
\lambda_0=\frac12(x\,dy-y\,dx),\qquad
\iota_{X_H}\omega_0=-dH,\qquad \frac{d}{dt}\varphi^t=X_H\circ \varphi^t.
\]
In particular, $d\lambda_0=\omega_0,
X_H=-H_y\partial_x+H_x\partial_y$.

\subsection{Normal forms and realizations}\label{sec:local-model}
In this section, we establish the following proposition, which provides a local tubular contact model near $\gamma$. Let $\mathbb D_c\subset \C$ be the standard disk of radius $c>0$.

\begin{prop}\label{prop:normalform}
Suppose that the transverse Poincar\'e germ of $\gamma$ is $k$-centrally symmetric, or formally centrally symmetric. Fix a class of frames with nonzero relative rotation $\sigma_\gamma$, and put $\eps_\gamma= \operatorname{sign}\sigma_\gamma$. There are smooth tubular coordinates $(v,z)\in \R/\Z\times \D_\eps$, with $\eps>0$ small enough, such that
\begin{equation}\label{eq:contact-model}
 \alpha=f(v,z)\,dv+\lambda_0,
 \qquad f(v,0)=T,\qquad d_zf(v,0)=0,
\end{equation}
where $f$ has only even transverse terms through degree $2k+2$, or to all orders, respectively. Moreover,
\begin{equation}\label{eq:definite}
 -\eps_\gamma D_z^2f(v,0)>0.
\end{equation}
Without the rotation assumption, the same normal form assertion holds without the inequality above.
\end{prop}
For a boundary framing, the choice of   $\eps_\gamma$ in Proposition \ref{prop:normalform} coincides with the sign by~\eqref{eq:sign-rotation}. There are several lemmas we need before the proof.

\begin{lem}[Smooth symplectic realization]
\label{lem:borel}
Let $\widehat\chi:(\mathbb R^2,0)\to
(\mathbb R^2,0)$ be a formal symplectic diffeomorphism. Then there exists a smooth local symplectic
diffeomorphism $\chi$ whose Taylor series is $\widehat\chi$. If $\widehat\chi$ is odd, $\chi$ can be chosen odd. Moreover, let $P$ be a smooth local symplectic diffeomorphism fixing the origin, and suppose
that, for some $k\geq1$, a formal symplectic conjugacy transforms $P$ into a germ whose even homogeneous terms of degrees $2,4,\ldots,2k$ vanish. Then there exist a smooth symplectic conjugacy $\chi$ and
an exactly odd smooth symplectic germ $N$ such that, with $Q=\chi^{-1}\circ P\circ\chi$, we have
\[
Q(z)-N(z)=O(|z|^{2k+2}).
\]
In particular,
$Q(-z)+Q(z)=O(|z|^{2k+2})$. If all even homogeneous terms vanish formally,
the remainder is flat at the origin. These conclusions also hold for smooth families parametrized by a compact smooth manifold.
\end{lem}

\begin{proof}
Write $\widehat\chi(z)=Az+\sum_{m\ge2}P_m(z)$, where $A$ is symplectic and $P_m$ is homogeneous of degree $m$. Choose a smooth compactly supported
cutoff $u$ equal to $1$ near the origin, and set $G_m(z)=u(z/\delta_m)P_m(z)$. By homogeneity, we have $\|G_m\|_{C^j}\le C_{m,j}\delta_m^{m-j}$ for every $j<m$. We may therefore choose $\delta_m>0$ so that $\|G_m\|_{C^j}\le 2^{-m}$ for every $j<m$. It follows that $f(z)=Az+\sum_{m\ge2}G_m(z)$ is smooth and has Taylor series $\widehat\chi$. Since $Df(0)=A$ is invertible, $f$ is a local
diffeomorphism.

Since $\widehat\chi$ is formally symplectic, the closed two-form
$\Omega=f^*\omega_0-\omega_0$ is flat at
the origin. The radial homotopy formula gives a flat one-form
\[
\eta_z(v)=\int_0^1 t\,\Omega_{tz}(z,v)\,dt,
\qquad d\eta=\Omega.
\]
On a sufficiently small disk, $\omega_s=\omega_0+s\Omega$ is symplectic
for $0\leq s\leq1$. Define $Y_s$ by
$\iota_{Y_s}\omega_s=-\eta$ and let $h_s$ be its local flow, with $h_0=\mathrm{id}$. Moser's identity gives
\[
\frac{d}{ds}h_s^*\omega_s
=h_s^*(\Omega+d\iota_{Y_s}\omega_s)=0.
\]
Thus $\chi=f\circ h_1$ is symplectic.
Since $Y_s$ is flat, $h_1$ has the identity Taylor series, and hence $\chi$ has Taylor series $\widehat\chi$.

If $\widehat\chi$ is odd, the even-degree polynomials $P_m$ vanish. The evenness of the cutoff makes $f$ odd. The forms $\Omega$, $\eta$, and $\omega_s$ are invariant under $z\mapsto-z$, so $Y_s$ and its flow are equivariant under this involution.
Consequently, $\chi$ is exactly odd.

We now prove the finite-order assertion.
Realize the given formal conjugacy smoothly as above, and let $Q=\chi^{-1}\circ P\circ\chi$.
By assumption, the Taylor polynomial
$J=j_0^{2k+1}Q$ is odd. Since $Q$ is
symplectic, we have
$
J^*\omega_0-\omega_0=O(|z|^{2k+1}).
$
Applying the same Moser construction to $J$, the radial primitive is $O(|z|^{2k+2})$, and the correcting flow differs from the identity by $O(|z|^{2k+2})$.

Moreover, since $J$ is odd, the Moser construction is equivariant under $z\mapsto-z$. It also produces an exactly odd smooth symplectic germ $N$ satisfying $N-J=O(|z|^{2k+2})$. Since
$Q-J=O(|z|^{2k+2})$, we obtain
$Q-N=O(|z|^{2k+2}),$ as claimed.

If the formal conjugate of $P$ is odd to
all orders, its formal Taylor series can
instead be realized by an exactly odd
smooth symplectic germ $N$. The difference $Q-N$ is then flat.

Finally, for a compact parameter space,
the cutoff radii can be chosen uniformly, including parameter derivatives. The Moser construction depends smoothly on the parameters and gives the same conclusions.
\end{proof}

In particular, we may realize a circle family of formal symplectic conjugacies smoothly and locally, without assuming convergence of the series. The following lemma gives a smooth circle family linear change of coordinates for a given symplectic path with positive rotation number to be positive.

\begin{lem}\label{lem:positive-path}
A class $[L]$ in the universal cover of $\Sp(2,\R)$ has a positive symplectic representative if and only if its rotation number is strictly positive. The positive representative $L_v,v\in[0,1]$, with $L_1=L$ can be chosen with
\begin{equation}\label{equ:positive-path}
 L_0=I_2,\qquad \dot L_v=J_0S_vL_v,
 \qquad S_v=S_v^T>0,
\end{equation}
and with $S_v$ smooth and periodic in $v\in\R/\Z$. The corresponding assertion for negative paths holds precisely for classes of strictly negative rotation.
\end{lem}
\begin{proof}
The equivalence without the periodicity requirement is~\cite[Lemma~3.11]{Edtmair2024}. We explain the periodic refinement. Start with a smooth positive representative. On very short endpoint intervals, replace its generator by a common constant positive definite matrix $S_0$, interpolating within the positive cone. The new generator $\widetilde S_v$ is constant near both endpoints. Its path $\widetilde L_v$ has endpoint $\widetilde L$ arbitrarily close to the prescribed endpoint $L$.

Choose $\chi$ equal to zero near $0$ and one near $1$, with derivative supported in a fixed interior interval, and set $B=\log(\widetilde L^{-1}L)\in\mathfrak{sp}(2,\R)$. The corrected path
$
 \widehat L_v=\widetilde L_v\exp(\chi(v)B)
$
ends at $A$. Its generator is
$
 \widehat S_v=\widetilde S_v
 -J_0\chi'(v)\widetilde L_vB\widetilde L_v^{-1}.
$
The correction is symmetric and arbitrarily small. Thus, positivity is preserved, and the generator is still equal to $S_0$ near both endpoints. The correction does not change the lifted homotopy class. This proves the periodic assertion. For a negative class, apply the positive assertion to its inverse and reverse the path, multiplying on the right by its endpoint inverse to start at the identity.
\end{proof}

The following lemma constructs a Hamiltonian isotopy with a prescribed symplectic linear path.

\begin{lem}
\label{lem:isotopy}
Let $P:(\mathbb R^2,0)\to(\mathbb R^2,0)$ be a smooth symplectic germ fixing the origin, whose Taylor expansion has no even-degree terms
of degree $\leq 2k$, or to all orders. Let $L_v$, $0\leq v\leq1$, be a smooth path in $\operatorname{Sp}(2,\mathbb R)$ from the identity to $DP(0)$, such that $\dot L_vL_v^{-1}$ extends smoothly and periodically in $v$. Then there exists a smooth Hamiltonian isotopy $\widehat\psi_v$ from the identity to $P$ such that $D\widehat\psi_v(0)=L_v$. Its Hamiltonian, normalized by $H_v(0)=0$,
is smooth and periodic in $v$. Moreover, for every $v$, the Taylor expansion of $\widehat\psi_v$ has no even-degree terms of degree $\leq 2k$, or to all orders, respectively.
\end{lem}

\begin{proof}
Set $L_1=DP(0)$ and $N=L_1^{-1}\circ P$.
Then $N$ is symplectic, fixes the origin, and satisfies $DN(0)=I_2$. Consider the contraction $N_s(z)=s^{-1}N(sz),s>0$, with $N_0=\id$. The identity
$
N_s(z)=\int_0^1 DN(tsz)\,z\,dt
$
shows that $N_s$ depends smoothly on
$(s,z)$, including at $s=0$.

Each $N_s$ is symplectic. Indeed, writing $D_s(z)=sz$, we have
$N_s=D_s^{-1}\circ N\circ D_s$.
Since $D_s^*\omega_0=s^2\omega_0$,
the dilation factors cancel and
$N_s^*\omega_0=\omega_0$. Moreover, if $N_m$ denotes the homogeneous term of degree $m$ in the Taylor expansion of $N$, the corresponding term of $N_s$
is $s^{m-1}N_m$. Thus the absence of
even-degree terms through degree $2k$,
or to all orders, is preserved.

Choose a smooth cutoff function $\chi:[0,1]\to[0,1]$ equal to zero near
$0$ and one near $1$, and define
$
\widehat\psi_v=L_v\circ N_{\chi(v)}.
$
Then $\widehat\psi_0=\id$,
$\widehat\psi_1=L_1\circ N=P$, and
$D\widehat\psi_v(0)=L_v$.
Every $\widehat\psi_v$ is symplectic
and has the required parity of its jets.

Let $X_v=\partial_v\widehat\psi_v
\circ\widehat\psi_v^{-1}$ be its generator. Since the isotopy
is symplectic, $\mathcal L_{X_v}\omega_0=0$.
Thus $-\iota_{X_v}\omega_0$ is closed
and, on a sufficiently small disk,
equals $dH_v$ for a unique Hamiltonian
normalized by $H_v(0)=0$. Near $v=0$ and $v=1$, the map $N_{\chi(v)}$ is constant. Hence $X_v(z)=J_0S_vz$, where
$S_v=-J_0\dot L_vL_v^{-1}$ is symmetric.
With our Hamiltonian convention, the normalized Hamiltonian near both
endpoints is $H_v(z)=\frac12\langle S_vz,z\rangle$. The assumed periodicity of $\dot L_vL_v^{-1}$ therefore implies that $H_v$ extends smoothly and periodically in $v$. Finally,
the same argument applies to all orders.
\end{proof}

The normalized Hamiltonian of this isotopy consequently satisfies
\begin{equation}\label{eq:H-jets}
 H_v(z)=\sum_{j=1}^{k+1}H_{2j}(v,z)+O(|z|^{2k+3}),
\end{equation}
with $H_{2j}$ homogeneous of degree $2j$. In the all-orders case it has only even transverse jets.

\begin{proof}[Proof of Proposition~\ref{prop:normalform}]
Choose a tubular chart $\Psi(v,z)$ with $\Psi(v,0)=\gamma(Tv)$ and transverse disks tangent to $\xi$ at the core. Parametric Darboux coordinates make the restrictions of $d\alpha$ to these disks equal to $\omega_0$. Let $\psi_v$ be the transverse transfer from the disk at $0$ to the disk at $v$, in these coordinates. As germs,
\[
 \psi_0=\id,\qquad\psi_1=P,\qquad\psi_{v+1}=\psi_v\circ P.
\]
All maps on any fixed compact time interval are defined on a common smaller disk $\D_\eps$. By Lemma~\ref{lem:borel}, choose a smooth symplectic $\chi$ such that $\widehat P=\chi^{-1}\circ P\circ \chi$ has the required odd jets.

Choose $L_v$ in the lifted class of the conjugated transverse linearized flow. If the rotation is nonzero, Lemma~\ref{lem:positive-path} makes its generator $S_v=-J_0\dot L_vL_v^{-1}$ smooth and periodic in $v$ and satisfy $\eps_\gamma S_v>0$. Apply Lemma~\ref{lem:isotopy} to obtain $\widehat\psi_v$ with endpoint $\widehat P$ and extend it by $\widehat\psi_{v+1}=\widehat\psi_v\circ \widehat P$. Define
\begin{equation}\label{eq:gauge}
C_v=\psi_v\circ\chi\circ\widehat\psi_v^{-1}, \qquad F(v,z)=\Psi(v,C_v(z)).
\end{equation}
The conjugacy identity implies $C_{v+1}=C_v$. Thus $F$ is a genuine tubular chart with transverse Darboux coordinates. Its transfer from $0$ to $v$ is $\widehat\psi_v$. The choice of lifted linear class keeps the prescribed framing class unchanged.

Let $H_v$ be the normalized Hamiltonian of $\widehat\psi_v$ and put $f=T-H_v$. In particular, $D_z^2f(v,0)=-S_v$. The kernel of $F^*d\alpha$ is spanned by $\partial_v+X_{H_v}$. Together with its restriction $\omega_0$ on transverse disks, this determines
\begin{equation}\label{eq:twoform-model}
 F^*d\alpha=df\wedge dv+\omega_0.
\end{equation}
The closed one-form $F^*\alpha-f\,dv-\lambda_0$ has zero period on the core and is therefore $dg$, with $g$ periodic and zero on the core. Because the transverse disks are tangent to $\xi$ along the core, $D_zg(v,0)=0$. Thus $g=O(|z|^2)$.

Finally, set
\begin{equation}\label{eq:strict-shift}
 \widetilde F(v,z)=\varphi^{-g(v,z)}\circ F(v,z).
\end{equation}
The variable-time identity gives $\widetilde F^*\alpha=F^*\alpha-dg=f\,dv+\lambda_0$. The map $\widetilde F$ fixes the core, has the same differential as $F$ there, and is a tubular diffeomorphism after shrinking the disk. Formula~\eqref{eq:H-jets} gives the parity of $f$. Since $D_z^2f(v,0)=-S_v$, it also gives~\eqref{eq:definite}. Every step was a coordinate change of the original contact form, and no perturbation or time reparametrization was made.
\end{proof}

\subsection{Formal strict contact involutions}\label{subsec:formal-strict-contact-involutions}
In this section, we see the formal central symmetry from another equivalent point of view.
\begin{defi}
A \emph{formal (smooth)} strict contact involution along $\gamma$ is a formal (smooth) tubular map $\mu$ along $\gamma$ with $\mu^2=\id$, fixing $\gamma$ pointwise, acting by $-\id$ on $\xi|_\gamma$, and satisfying $\mu^*\alpha =\alpha$ to all transverse orders. Here, all identities are understood as identities of formal (convergent) Taylor series in directions transverse to $\gamma$, with smooth, periodic coefficients along the orbit.
\end{defi}

\begin{prop}\label{prop:involution}
Let $\gamma$ be a periodic Reeb orbit of $(M,\alpha)$. Then $\gamma$ is formally centrally symmetric if and
only if there exists a formal strict contact involution along $\gamma$. In particular, the existence of a smooth strict contact involution is sufficient for formal central symmetry.
\end{prop}

\begin{proof}
Suppose first that $\gamma$ is formally centrally symmetric. By Proposition~\ref{prop:normalform},
without the definiteness requirement \eqref{eq:definite}, there are formal tubular coordinates in which $\alpha=f(v,z)\,dv+\lambda_0$, with $f(v,z)$ formally even in $z$. Since $\lambda_0$ is invariant under $z\mapsto-z$, the involution $\mu_0(v,z)=(v,-z)$ preserves $\alpha$ formally. It fixes the core pointwise and acts as $-\id$ on its contact planes. Conjugating back gives the required formal strict
contact involution.

Conversely, suppose that such a formal strict contact involution $\mu$ exists. Choose tubular coordinates $(v,z)$ along $\gamma$, adapted to the splitting into the
Reeb direction and the contact planes, so that $D\mu$ acts as $\id$ on the Reeb direction and as $-\id$ on the contact planes.

Let $\mu_0(v,z)=(v,-z)$ and
$
\Phi=\tfrac12(\id+\mu_0\circ\mu).
$
The average is taken in local real lifts of the angular coordinate $v$. Since $\mu$ fixes the core, these expressions are compatible with the periodic identification of $v$. Using $\mu^2=\mu_0^2=\id$, we obtain $\Phi\circ\mu =\mu_0\circ\Phi$. Moreover, $\Phi$ fixes the core and $D\Phi=\id$ along it. Thus $\Phi$ is an invertible formal tubular coordinate change which transforms $\mu$ into $\mu_0$. In these coordinates, the transverse disk $D=\{v=0\}$ is invariant under $\mu_0$. Its induced area form $\omega_1=d\alpha|_D$ is also invariant under $I:z\mapsto -z$, since $\mu$ preserves $\alpha$ formally.

We may now choose formal Darboux coordinates on $D$ without destroying this symmetry. Indeed, after normalizing $\omega_1$ at the
origin, the form $\Omega=\omega_1-\omega_0$ is invariant under $I$. Its radial homotopy primitive $\eta$, satisfying $d\eta=\Omega$,
is invariant under $I$. Consequently, following the Moser argument, we obtain a formal vector field defined by $\iota_{Y_s}(\omega_0+s\Omega)=-\eta$ which is $I$-equivariant. Its formal flow therefore commutes with $I$ and transforms $\omega_1$ into $\omega_0$. Thus the involution remains $I$ in the resulting Darboux coordinates.

Finally, a formal strict contact involution preserves the Reeb vector field and hence commutes with its flow. Since $D$ is invariant
under the involution, its local Poincar\'e return map $P$ commutes formally with $I$. Therefore $P(-z)=-P(z)$ as an identity of formal Taylor series. This proves that $\gamma$ is formally centrally symmetric.

A smooth strict contact involution with the stated properties gives a formal Taylor series by taking its Taylor series, and is therefore sufficient.
\end{proof}

\section{Sufficiency of Theorems~\ref{thm:main} and~\ref{thm:finite}}\label{sec:descent}
For the sufficiency in Theorems~\ref{thm:main} and \ref{thm:finite}, the proof is based on the following two subsections: a quadratic local regularization and a globalization of the local constructions.
\subsection{Quadratic local regularization}
Assume that every binding has nonzero relative rotation and is $k$-centrally symmetric, with the all-orders interpretation when $k=\infty$. We need the following lemma.
\begin{lem}\label{lem:sqrt}
Let $u(a,\rho)$ be a smooth vector-valued function for $\rho\geq0$, with $a$ in a compact smooth parameter space. For $m\geq1$, the function $U(a,\ell)=u(a,\sqrt\ell)$ is $C^m$ at $\ell=0$ if and only if
\[
 \partial_\rho^{2j+1}u(a,0)=0,\qquad 0\leq j\leq m-1.
\]
Vanishing of all odd derivatives gives smoothness. The statement holds locally in the parameter space and componentwise for vector-valued functions.
\end{lem}
\begin{proof}
Under the stated vanishing, Taylor's formula gives
\[
 u(a,\rho)=\sum_{j=0}^m u_{2j}(a)\rho^{2j}+\rho^{2m+1}\mathcal R(a,\rho),
\]
with $\mathcal R$ smooth. Mixed derivatives of total order at most $m$ satisfy
\[
 \partial_a^\beta\partial_\ell^j
 \bigl(\ell^{m+1/2}\mathcal R(a,\sqrt\ell)\bigr)
 =O(\ell^{m+1/2-j}).
\]
These derivatives tend to zero, and induction shows that they are the derivatives of the continuous extension. Conversely, the first nonzero odd term of degree $2j+1$ produces a nonzero multiple of $\ell^{j+1/2}$, whose $(j+1)$st derivative is not continuous at zero.
\end{proof}
Notice that this argument uses Taylor remainders, not convergence of a Taylor series. In the smooth case, it applies in every order; see \cite{Whitney1943}.

For each binding, we consider the model~\eqref{eq:contact-model}. Let $\hat f(v,\ell,\theta)=f(v,\sqrt\ell e^{i\theta})$. The absence of odd terms of degree $\leq 2k+1$ makes $\hat f$ of class $C^{k+1}$. It is smooth in the all-orders case. The pulled-back forms are
\begin{equation}\label{eq:omega-hat}
 \begin{aligned}
 \widehat\alpha=\hat f\,dv+\tfrac\ell2\,d\theta,\quad
 d\widehat\alpha=\partial_\ell\hat f\,d\ell\wedge dv+\partial_\theta\hat f\,d\theta\wedge dv+\tfrac12d\ell\wedge d\theta.
 \end{aligned}
\end{equation}
They are contact up to the boundary, since $\widehat\alpha\wedge d\widehat\alpha=\tfrac12(\hat f-\ell\partial_\ell\hat f)\,dv\wedge d\ell\wedge d\theta$ and $\hat f-\ell\partial_\ell\hat f=T+O(\ell)>0$ for every $\ell\geq 0$ sufficiently small. The Reeb vector field is
\begin{equation}\label{eq:reeb-hat}
 \widehat R=
 \frac{\partial_v+2\partial_\theta\hat f\,\partial_\ell-2\partial_\ell\hat f\,\partial_\theta}{\hat f-\ell\partial_\ell\hat f}.
\end{equation}

Write $f(v,\rho e^{i\theta})=T+a_2(v,\theta)\rho^2+O(\rho^3)$. At the boundary $\ell=0$, we have
$\widehat R|_{\ell=0}=\frac1{T}(\partial_v-2a_2\partial_\theta)$, $\eps_\gamma a_2(v,\theta)<0$, and then
\[
\eps_\gamma\dot\theta = -\frac{\eps_\gamma}{T}\cdot 2a_2=
-\frac{\eps_\gamma}{T}
\langle D_z^2f(v,0)e^{i\theta} ,e^{i\theta}\rangle>0.
\]
The angular pages $\theta=2\pi\eps_\gamma s,\, s\in\R/\Z$, are therefore transverse. Their area forms are
\begin{equation}\label{eq:page-area}
 \widehat\omega_s
 =\partial_\ell\hat f(v,\ell, 2\pi\eps_\gamma s)\,d\ell\wedge dv,
\end{equation}
which are nonvanishing at $\ell=0$.
Then we obtain
\begin{prop}[Quadratic local regularization]\label{prop:quadratic-local-regularization}
Under the hypotheses for sufficiency, each binding has smooth transverse Darboux coordinates in the prescribed framing in which $\ell=\rho^2$ gives a $C^{k+1}$ contact form and $C^k$ extensions of its two-form and original Reeb vector field. The latter is tangent to the boundary and satisfies $\eps_\gamma\dot\theta>0$ there. The restricted area form on every angular page is nonvanishing at the boundary. All extensions are smooth in the all-orders case.
\end{prop}

\begin{rem}
Write a smooth page as $\theta= \vartheta(v,\rho)$ in a contact chart $\alpha=f\,dv+\lambda_0$. Without the parity assumption, suppose its proper lift is transverse to $\overline R$ along the boundary torus. Direct restriction gives
\[
 d\alpha|_\Sigma=(c(v)\rho+O(\rho^2))\,dv\wedge d\rho,
 \quad c(v)=-2a_2(v,\vartheta(v,0))-\partial_v\vartheta(v,0)\ne0.
\]
Suppose a regularizing coordinate $\ell$ keeps $v$ as longitude and gives area $a(v,\ell)\,dv\wedge d\ell$, with $a(v,0)\ne0$. Then
\begin{equation}\label{eq:rigid-scale}
 \int_0^\ell a(v,u)\,du
=\int_0^\rho\bigl(c(v)s+O(s^2)\bigr)\,ds, \qquad \ell=\frac{c(v)}{2a(v,0)}\rho^2+o(\rho^2).
\end{equation}
This gives a necessary leading scale. However, it does not imply quadratic regularization.
\end{rem}

\subsection{Globalizing the local construction}\label{sec:global}
We now pass from the local angular collars to a global open book. This step concerns the choice of pages and closely relate to the Schwartzman--Fried--Sullivan theory of global cross sections and positive cohomology classes; see~\cite{Schwartzman1957,Sullivan1976,Fried1982} and the formulation adapted to links of periodic orbits in~\cite{Hryniewicz2020}.

Let $y\in H^1(M_B;\Z)$ be the class dual to $\Sigma$. In a page-framed boundary torus, it evaluates as $0$ on the longitude and $\eps_\gamma$ on the meridian. We obtain %The lifted Reeb vector field is smooth and tangent to $\partial M_B$, with radial component $O(\rho)$.

\begin{lem}\label{lem:bounded-return}
Suppose all page-relative boundary rotations are nonzero. Then the first-return time to $\Int\Sigma$ is bounded above. Moreover, $y$ has a smooth closed representative $\eta$ on $M_B$ satisfying $\eta(\overline R)>0$ everywhere. In a collar where $\eps_\gamma\dot\theta>0$, this representative can be chosen as $\eps_\gamma d\theta/(2\pi)$.
\end{lem}

\begin{proof}
The uniform-return argument is related to the proof of \cite[Section~3]{Hryniewicz2020}; we include the details and the positive closed-form construction needed here.

We first prove the uniform bound on return times. Fix a binding component $\gamma$ and choose a collar with tubular coordinates $(v,\rho,\theta)$, where $\rho\geq0$, the boundary is $\{\rho=0\}$, and $\overline\Sigma =\{\theta=0\}$. For every positive integer $n$, by assumption, the lifted angular displacement after $n$ binding periods differs from $2\pi n\sigma_\gamma$ by a uniformly bounded amount. %as for iterates of a lift of an orientation-preserving circle homeomorphism.
For $n$ sufficiently large, there exists a time $T_\gamma>0$ such that
$
\eps_\gamma \bigl(\theta(T_\gamma)-\theta(0)\bigr)>3\pi
$
for every boundary initial condition in the lift angular coordinate. By continuity, after shrinking the collar, every such trajectory starting in the interior must cross $\Int\Sigma$ within this time. Moreover, since the complement of these collars is compact, transversality and compactness give a uniform upper bound for these hitting times. Thus, every interior trajectory meets $\Int\Sigma$ within some time $T$. It also bounds all successive return times.

We next construct a closed representative of $y$. Since $\overline\Sigma$ is a compact, properly embedded, cooriented surface in $M_B$, it has a neighborhood with signed normal smooth coordinate $s\in(-\eps,\eps)$. Choose a smooth nonnegative bump function $h$, even about $s=0$, positive in the interior of its support and vanishing outside, and satisfying $\int_{-\varepsilon}^{\varepsilon}h(s)\,ds=1$.
 Then $\eta_0=h(s)\,ds$ is a smooth, closed one-form, and represents the class $y$ dual to $\overline\Sigma$.

We claim that integration of $\eta_0$ along a trajectory differs from its signed intersection count with $\overline\Sigma$ by a uniformly bounded amount. Indeed, define a smooth circle-valued function $q:M_B\to\mathbb R/\mathbb Z$ by $q(x)=\int_{-\infty}^{s(x)} h(t)\,dt \pmod{\mathbb Z}$. It satisfies $\eta_0=q^*dt$, and $\overline\Sigma =q^{-1}(1/2)$. Lifting $q$ along any trajectory segment, its total increment is the signed number of crossings of this level, up to a uniformly bounded endpoint error. All its interior crossings of $\overline\Sigma$ are positive. Since their successive time gaps are bounded by $T$, the number of crossings during an interval of length $L$ is at least $L/T-2$. It follows that there exist constants $c>0$ and $C>0$, independent of the initial point, such that $\int_0^L \eta_0(\overline R)
(\overline\varphi^t(x))\,dt \geq cL-C$. This holds for every interior point and, by continuity, also for points on $\partial M_B$.

For sufficiently large $L$, define
\[
\eta_L=\frac1L\int_0^L
(\overline\varphi^t)^*\eta_0\,dt.
\]
Each flow map is isotopic to the identity, so $\eta_L$ is closed and represents $y$. Moreover,
\[
\eta_L(\overline R)
=\frac1L\int_0^L \eta_0(\overline R)
\circ\overline\varphi^t\,dt
\geq c-\frac{C}{L}>0.
\]
%Thus $\eta_L$ is the required positive closed representative, except possibly for the prescribed local expression.

We now consider the local expression near the boundary torus. Fix a binding component $\gamma$ with a collar $C_\gamma$ on which $\eps_\gamma\dot\theta>0$, including the boundary. Set $\eta_{\mathrm{loc}}=\eps_\gamma
d\theta/(2\pi)$. This form is closed
and positive on $\overline R$. By the page-relative orientation convention, the restriction of $y$ to $C_\gamma$ is represented by $\eta_{\mathrm{loc}}$. Since $\eta_L$ also represents $y$, the closed form $\eta_{\mathrm{loc}}-\eta_L$ is exact on $C_\gamma$. Hence there exists a smooth function $g_\gamma: C_\gamma\to\mathbb R$ such that
$dg_\gamma=\eta_{\mathrm{loc}}-\eta_L$. We normalize $g_\gamma$ to vanish at one marked point. After restricting to a closed subcollar, $g_\gamma$ is bounded.

To establish the interpolation between $\eta_L$ and $\eta_{\rm loc}$, we choose a smooth radial cutoff $\chi(\rho)$ equal to one for $\rho\leq\rho_{\rm in}$ and zero for $\rho\geq\rho_{\rm out}$, where $0<\rho_{\rm in}<\rho_{\rm out}$
lie within the chosen collar. Define
\[
\eta'=\eta_L+d(\chi g_\gamma)
=(1-\chi)\eta_L+
\chi\eta_{\mathrm{loc}}+
g_\gamma\,d\chi.
\]
This form is closed, represents $y$,
and equals $\eta_{\mathrm{loc}}$
on the smaller collar. Moreover, since $\eta_L(\overline R)>0$ and
$\eta_{\mathrm{loc}}(\overline R)>0$
on the chosen closed collar, there
exists $c>0$ such that
\[
(1-\chi)\eta_L(\overline R)
+\chi\eta_{\mathrm{loc}}(\overline R)
\geq c.
\]
The vector field $\overline R$ is smooth and tangent to the boundary $\{\rho=0\}$. Consequently,
$d\rho(\overline R)=O(\rho)$, and hence $|g_\gamma\,d\chi(\overline R)|
\leq C|\rho\chi'(\rho)|$ for a constant $C$ independent of $\chi$.
We choose $\chi$ to vary slowly as a
function of $\ln\rho$. More precisely, it can be arranged that
\begin{equation}\label{equ: rho_in small}
\sup_{\rho>0}|\rho\chi'(\rho)|\leq
\frac{C'}{\ln(\rho_{\rm out}/\rho_{\rm in})},
\end{equation}
where $C'$ is independent of the two
radii. Keeping $\rho_{\rm out}$ fixed
and taking $\rho_{\rm in}$ sufficiently small makes the last contribution $\leq c/2$. Therefore, $\eta'(\overline R)>0$ throughout the collar.

Performing this modification in disjoint collars of the binding components gives a smooth closed form $\eta$ representing $y$, strictly positive on $\overline R$,
and equal to $\eps_\gamma d\theta/(2\pi)$ on a smaller collar whenever
$\eps_\gamma\dot\theta>0$.
\end{proof}

\begin{prop}\label{prop:global-book}
Under the hypotheses of Theorem~\ref{thm:main} or Theorem~\ref{thm:finite}, the prescribed local angular models extend to a transverse signed open book with binding $B$. More precisely, writing $y=\operatorname{PD}[\overline\Sigma]
\in H^1(M_B;\mathbb Z)$, there exists a smooth fibration $\pi:M_B\to\mathbb R/\mathbb Z$ such that $\pi^*[ds]=y$,
$d\pi(\overline R)>0$, and, near each boundary torus, $\pi=\eps_\gamma\theta/(2\pi)+c_\gamma$ for some constant $c_\gamma$. Its fibers blow down to smooth global surfaces of section having the same topological type as $\Sigma$. If an initial transverse open book extends to $\Phi:M_B\to\R/\Z$ such that $y=[d\Phi]$ and $d\Phi(\overline R)>0$ everywhere, the new fibration $\pi$ can be chosen to agree with $\Phi$ outside arbitrarily small prescribed binding neighborhoods.
\end{prop}
\begin{proof}
By Proposition~\ref{prop:normalform}, there are local angular models satisfying $\eps_\gamma\dot\theta>0$ in sufficiently small binding collars. Lemma~\ref{lem:bounded-return} then provides a smooth closed one-form $\eta$
representing $y$, positive on $\overline R$, and equal to $\eps_\gamma d\theta/(2\pi)$ in smaller collars.
Since $y$ is integral, integration of $\eta$ modulo $\mathbb Z$ defines a smooth map $\pi:M_B\to\mathbb R/\mathbb Z$ with $d\pi=\eta$. The map is well-defined because all periods of $\eta$ are integers. Compactness gives a constant $a>0$ such that $d\pi(\overline R)\geq a$ everywhere. Hence, the map $\pi$ is a submersion, and its restriction to each boundary torus is also a submersion, since
$\pi=\eps_\gamma\theta/(2\pi)+c_\gamma$.
Thus $\pi$ is a smooth fibration. Moreover, along each trajectory, a real lift of $\pi$ increases with speed at least $a$. Consequently, the hitting times are uniformly bounded, and the fibers are compact global surfaces of section in $M_B$. Since each fiber is given by $\theta=\text{const}$ near a boundary torus, under the blow-down map, these fibers extend smoothly to surfaces bounded by the binding orbit. The resulting pages define a transverse signed open book with binding $B$.

We next compare their topology with $\Sigma$. Let $F$ be a fiber of $\pi$.
Since $\eta$ has integration $\eps_\gamma=\pm1$ on a meridian of each boundary torus, the integral class $y$ is primitive. As $M_B$ is connected, we first claim that $F$ is also connected. Indeed, %the number of fiber components equals the index of the image of $\pi_*:\pi_1(M_B)\to\mathbb Z$, which is one because $y$ is primitive. Furthermore,
the local expression for $\pi$ shows that $F$ has exactly one boundary circle on each boundary torus. Thus $F$ and $\overline\Sigma$ have the same number $b$ of the boundary components. To compare their genus, consider the
infinite cyclic cover of $\Int M_B$
associated with $y$. Since $\Sigma$
is a global surface of section, the
first-return suspension identifies this
cover with $\Int\Sigma\times\mathbb R$.
On the other hand, since $\pi$ represents the same class $y$, its restriction to $\Int M_B$ identifies the same cover with $\Int F\times\mathbb R$. It follows that $\Int\Sigma$ and $\Int F$
are homotopy equivalent. Hence
$\chi(\Sigma)=\chi(F)$. Since both surfaces are connected and orientable, with the same number of boundary components, then $g(\Sigma)=g(F)$. Hence, $F$ and $\overline \Sigma$ have the same topological type.

Finally, suppose that the smoothly extended fibration $\Phi:M_B\to\R/\Z$ represents $y=[d\Phi]$ and satisfies
$d\Phi(\overline R)>0$ on all of $M_B$. Fix arbitrarily small binding neighborhoods on which the prescribed local forms $\eta_{\mathrm{loc}}=
\eps_\gamma d\theta/(2\pi)$
are positive on $\overline R$.
Since $\eta_{\mathrm{loc}}$ and $d\Phi$
represent the same class on each collar,
there is a smooth real-valued function
$g_\gamma$ satisfying $dg_\gamma= \eta_{\mathrm{loc}}-d\Phi$. Choose radial cutoffs $\chi_\gamma$ supported
in the prescribed collars and equal to one near their inner boundaries. Define
$$
\pi:=\Phi+\sum_\gamma\chi_\gamma g_\gamma \pmod{\mathbb Z}.
$$
where $\pi=\Phi$ outside the prescribed
binding neighborhoods, while $d\pi= \eta_{\mathrm{loc}}$ near the binding. Finally, it suffices to establish the transversality. We follow the steps in Lemma \ref{lem:bounded-return}. Choose the cutoffs to vary slowly in $\ln\rho$. Since $\overline R$ is tangent to the boundary, $d\rho(\overline R)=O(\rho)$, we obtain
$
|g_\gamma d\chi_\gamma(\overline R)|
\leq C_\gamma|\rho\chi_\gamma'(\rho)|
$
and \eqref{equ: rho_in small}. By taking the inner cutoff radius
sufficiently small, $|g_\gamma d\chi_\gamma(\overline R)|$ becomes
arbitrarily small. Since $(1-\chi)d\Phi(\overline R)
+\chi\eta_{\mathrm{loc}}(\overline R)
\geq c$ is positive, hence $d\pi(\overline R)>0$ everywhere, completing the proof.
\end{proof}

\begin{prop}\label{prop:travel}
The open book of Proposition~\ref{prop:global-book}, constructed with a normal form of order $k$, has $C^k$ extensions of its area forms, hitting times, and hitting maps after quadratic regularization. They are smooth in the all-orders case. The hitting maps are diffeomorphisms preserving the corresponding page area forms, which are nondegenerate everywhere.
\end{prop}

\begin{proof}
Use $\ell=\rho^2$ in the inner angular collars and the original smooth structure elsewhere. We obtain a new smooth structure $\widehat M_B$. On their overlaps in $\rho>0$ these structures are compatible. Formulas~\eqref{eq:omega-hat}-\eqref{eq:reeb-hat} give the required extensions of the contact form $\widehat\alpha$ and Reeb field $\widehat R$. The boundary is invariant, and the phase velocity $d\pi(\widehat R)$ has a positive lower bound on the compact regularized manifold.

Lift the phase to $\R$ along trajectories. We then obtain a smooth fibration $\tilde \pi: \widehat M_B=\widehat \Sigma\times \R\rightarrow \R$ with fibers $\widehat \Sigma_s=\widehat \Sigma\times \{s\},\forall s\in\R$. For $t\geq s$, the hitting time $\tau_{s,t}(x)$ is determined by
\[
 \widetilde\pi\bigl(\varphi^{\tau_{s,t}(x)}(x)\bigr)=t,
 \qquad x\in\widehat\Sigma_s.
\]
The derivative with respect to the time variable is positive. Smooth dependence of the flow and the implicit function theorem give joint $C^k,k\geq 1$ dependence of $\tau$ on $(s,t,x)$, also at the boundary. This may be applied after extending the coefficients across boundary charts. Backward flow provides the inverse maps. In the interior, the variable-time identity gives
\[
 \psi_{s,t}^*\alpha_t=\alpha_s+d\tau_{s,t},
 \qquad \psi_{s,t}^*\omega_t=\omega_s.
\]
The second identity extends to the boundary by continuity, and its nondegeneracy follows from~\eqref{eq:page-area}. Taking $t=s+1$ gives the return maps and times.
\end{proof}
These propositions prove sufficiency in Theorems~\ref{thm:main} and~\ref{thm:finite}.

After symplectic identification of the fibers over a parameter interval, hitting maps give a symplectic isotopy on a fixed surface. On a planar surface, a boundary-preserving symplectic isotopy is Hamiltonian, i.e., the closed form $\iota_{X_s}\omega$ has zero periods on boundary circles, which generate first homology. On a positive-genus page, handle periods may remain.  In Section \ref{sec:winding}, we only deal with the disk case.

\section{Necessity of Theorems~\ref{thm:main} and~\ref{thm:finite}}\label{sec:necessity}
\begin{prop}\label{prop:necessity}
A $C^k$ quadratic regularization forces the binding germ to be $k$-centrally symmetric. A smooth quadratic regularization forces formal central symmetry. In either case, the relative rotation is nonzero.
\end{prop}
\begin{proof}
In the tubular Darboux coordinates required for quadratic regularization in Definition~\ref{def:open-book-regularization}, write $d\alpha=\omega_0+\beta\wedge dv$, where $\beta$ is transverse. Closedness gives $d_z\beta=0$, so $\beta=d_zf$ for a smooth periodic $f$. Normalize $f$ such that $f(v,0)=T$. Since the core is a Reeb orbit, $d_zf(v,0)=0$. The characteristic field is $\partial_v+X_{-f}$.

At the level of transverse jets write $f(v,\rho e^{i\theta})=T+\sum_{m\geq2}a_m(v,\theta)\rho^m$. The coefficient of $d\ell\wedge dv$ after $\ell=\rho^2$ is
\begin{equation}\label{eq:forced-parity}
 \partial_\ell f(v,\sqrt{\ell}e^{i\theta})=\frac{f_\rho(v,\rho e^{i\theta})}{2\rho}
 =\sum_{m\geq2}\frac m2a_m(v,\theta)\ell^{m/2-1}.
\end{equation}
For $m=2j+1$, this is a multiple of $\ell^{j-1/2}$, which is not $C^j$ unless it vanishes. By assumption, Taylor expansion with remainder, subtracting the lower even terms successively, therefore gives $a_3=a_5=\cdots=a_{2k+1}=0$. Thus $X_{-f}$ has no even homogeneous terms of degrees $2,4,\ldots,2k$. The same holds for its time-dependent flow. Note that the odd jets form a group under composition and inversion, and the finite jet equations have unique solutions starting at the identity. Its time-one holonomy is the Poincar\'e germ in the chosen Darboux coordinates. This proves $k$-central symmetry. In the smooth case, the argument works in every order in the same coordinates.

At the boundary the kernel of the extended two-form is spanned by $\partial_v-2a_2\partial_\theta$. The extended Reeb vector field required in the definition admits a positive $v$-component and is transverse to the regularized pages $\theta= \text{const}$. Hence $-\eps_\gamma a_2>0$ everywhere on the boundary torus. Hence, the angular speed of the boundary flow has a strictly positive signed lower bound, giving $\eps_\gamma\sigma_\gamma>0$.
\end{proof}
This proves necessity and completes Theorems~\ref{thm:main} and~\ref{thm:finite}.

\section{Page regularization beyond formal central symmetry}
\label{sec:beyond-parity}

We now study the regularization of a single global surface of section when formal central symmetry fails. Unlike
quadratic regularization, we allow changes of the boundary smooth structure that need not arise from smooth transverse Darboux coordinates.
Our approach uses action-angle coordinates associated with the leading resonant Hamiltonian. Under a definiteness assumption, these coordinates provide smooth regularizations of the page area form, the return map, and the original Reeb
return time.

We first establish the local action-angle model and then show how to modify the given section near its binding to
incorporate the new coordinates. The section remains unchanged outside an arbitrarily small binding neighborhood.
Since the return dynamics is already smooth in the interior, it suffices to establish the required extensions near
the boundary.

\subsection{Local action-angle coordinates}\label{gen:sec:action}
Identify the transverse plane with $\C$ by writing $z=x+iy=\rho e^{i\theta}$, where $\rho\geq0$ and $\theta\in\R/(2\pi\Z)$. Set $I=\rho^2/2$. Then
\[
\omega_0=dx\wedge dy=dI\wedge d\theta,
\qquad \lambda_0=\frac12(x\,dy-y\,dx) =I\,d\theta.
\]
Throughout this section, Hamiltonian vector fields are defined by $\iota_{X_K}\omega_0=-dK$. Write $R_\delta(z)=e^{i\delta}z$ for rotation
through the angle $\delta$. We first construct action-angle coordinates for a Hamiltonian with a definite leading homogeneous term.

\begin{lem}\label{gen:lem:centre}
Let $K:(\R^2,0)\to\R$ be a smooth Hamiltonian germ whose first nonzero homogeneous term $K_{2m}$ has even degree $2m\geq2$ and is positive on $\R^2\setminus\{0\}$. Then, on a sufficiently small punctured disk, there are symplectic coordinates $(\ell,\vartheta)$ such that $\ell$ is the area enclosed by the corresponding level of $K$, divided by $2\pi$, and $K=E(\ell)$, where $E$ is smooth at zero and satisfies
\[
E(\ell)=c\ell^m+O(\ell^{m+1}),\qquad c>0.
\]
Writing $R=\sqrt{2\ell}$, the coordinate changes and their inverses extend smoothly in the signed radial variable $R$ and the angular variables. In particular, the original radius can be
written as $\rho=R\,u(R,\theta)$, where $u$ is smooth and positive. Moreover, if $K$ is invariant under $R_{2\pi/n}$, the angular coordinate can be chosen so that
\begin{equation}\label{gen:eq:equiv}
\vartheta(R,\theta+2\pi/n)
=\vartheta(R,\theta)+2\pi/n.
\end{equation}
The same conclusions hold when $K_{2m}$ is negative definite, with $E(\ell)=-c\ell^m+O(\ell^{m+1})$.
\end{lem}
\begin{proof}
We first assume that $K_{2m}$ is positive. In polar coordinates, write
$K_{2m}(\rho e^{i\theta})=\rho^{2m} A(\theta)$, where $A(\theta)>0$. Thus, for $\rho>0$ sufficiently small,
$\partial_\rho K>0$. In particular,
the small positive levels of $K$ are
smooth star-shaped curves surrounding
the origin.

Introduce an auxiliary radial parameter
$a>0$ by setting $K(\rho e^{i\theta}) =a^{2m}$. The corresponding level curve can be written as $\rho=a\,u_0(a,\theta)$. Indeed, the equation
$
K(a\,u_0(a,\theta)\,e^{i\theta})=a^{2m}
$
can be divided by $a^{2m}$ and extends
smoothly to $a=0$. At $a=0$ it reduces
to $u_0^{2m}A(\theta)=1$. Then the implicit function theorem gives a unique smooth positive solution $u_0(a,\theta)$, defined also for small
negative $a$, with $u_0(0,\theta)= A(\theta)^{-1/(2m)}$. Since changing $a$ to $-a$ amounts to changing the polar angle by $\pi$, uniqueness gives $u_0(-a,\theta)=u_0(a,\theta+\pi)$.

Let $\ell(a)$ denote the area enclosed
by $K=a^{2m}$, divided by $2\pi$. The polar area formula gives
\begin{equation}\label{gen:eq:even-action}
\ell(a)=\frac{a^2}{4\pi}
\int_0^{2\pi}u_0(a,\theta)^2\,d\theta
=a^2u_1(a^2),
\end{equation}
where $u_1$ is smooth and $u_1(0)>0$.
The second equality follows because
the integral is a smooth even function
of $a$. The inverse function theorem gives $a^2=s(\ell)$, with $s$ smooth,
$s(0)=0$ and $s'(0)>0$. Consequently,
$K=a^{2m}=s(\ell)^m$, proving that
$E(\ell)$ is smooth and has the stated
expansion.

We now construct the angular coordinate.
Since $R=\sqrt{2\ell}$, the preceding
relations give $a=R\,u_2(R^2)$, with
$u_2>0$ smooth. Hence the original
radial variable is $\rho=R\,u(R,\theta)$, with $u>0$ smooth in signed $R$. In particular, the original action
$I=\rho^2/2$ can be written as $I=R^2a_0(R,\theta)$, where $a_0$
is smooth in signed $R$ and $a_0(0,\theta)>0$. Although $I$ need not be smooth as a function of $\ell$ at zero, its derivative satisfies
\[
\partial_\ell I=\frac1R\partial_R I
=2a_0(R,\theta)+R\partial_Ra_0(R,\theta).
\]
Thus $\partial_\ell I$ extends smoothly
in $(R,\theta)$ to $R=0$ and is strictly
positive there. We now define the action and angular variable as
\[
S(\ell,\theta)
=\int_0^\theta I(\ell,\phi)\,d\phi,
\qquad
\vartheta=\partial_\ell S.
\]
By the definition of $\ell$, $S(\ell,2\pi)=2\pi\ell$. Moreover,
$\partial_\theta\vartheta
=\partial_\ell I>0$ near $\ell=0$. Thus $\theta\mapsto\vartheta$ is an orientation-preserving circle
diffeomorphism, depending smoothly on signed $R$, whose inverse has the same regularity. We do not require $\vartheta$ to be smooth in $\ell$ at zero.

Set $G=S-\ell\vartheta$. Differentiating $S$ gives
\begin{equation}\label{gen:eq:exact-action}
I\,d\theta=\ell\,d\vartheta+dG,
\qquad
dI\wedge d\theta=d\ell\wedge d\vartheta.
\end{equation}
Thus $(\ell,\vartheta)$ are symplectic
action-angle coordinates. The function $G$ is single-valued, since both $S-\ell\theta$ and $\vartheta-\theta$ are periodic. Furthermore, $I=R^2a_0(0,\theta)+O(R^3)$ implies that the leading term of $S$ is proportional to $\ell$ and hence cancels in $G=S-\ell\partial_\ell S$. Therefore $G=O(R^3)$, smoothly in signed $R$.

Finally, suppose that $K$ is invariant
under rotation by $2\pi/n$. Then
$I(\ell,\theta)$ has the same symmetry.
Its integral over an angular interval
of length $2\pi/n$ is $2\pi\ell/n$.
Taking the $\ell$-derivative gives
\eqref{gen:eq:equiv}. The same calculation shows that $G$ is invariant under this rotation.

For negative definite $K_{2m}$, we apply
the preceding construction to $-K$.
\end{proof}

Notice that these coordinate changes are
smooth in the radial and angular variables on the real blow-up, but need not define smooth Cartesian coordinate changes at $z=0$. This distinction is essential for the page regularization considered below. We now apply the lemma to the local contact model.

Let $t\in\R/(2\pi\Z)$ parametrize the binding, let $z=x+iy=\rho e^{i\theta}$ be the transverse coordinate, and let $\nu=p/n>0$, where $p,n$
are relatively prime. Consider
\begin{equation}\label{gen:eq:model}
\alpha=
\bigl(C-\nu I-K(e^{-i\nu t}z)
-\mathcal R(t,z)\bigr)dt+\lambda_0,
\qquad C>0.
\end{equation}
Here $I=|z|^2/2$, $K$ satisfies the assumptions of Lemma \ref{gen:lem:centre} with $m\geq2$, and $K\circ R_{2\pi/n}=K$. The function
$\mathcal R$ is smooth, $2\pi$-periodic
in $t$, and flat at $z=0$, uniformly with
all its $z$-derivatives. The rotational symmetry of $K$ makes \eqref{gen:eq:model} well-defined under
$t\mapsto t+2\pi$. After shrinking the
tube, $\alpha$ is a contact form, and its
binding has relative rotation $\nu$ in
the radial framing.

For reference, writing
$f=C-\nu I-K(e^{-i\nu t}z)-\mathcal R$,
the Reeb vector field on the punctured
tube is
\[
R_\alpha=
\frac{\partial_t+f_\theta\partial_I -f_I\partial_\theta}{f-If_I}.
\]
We shall construct new page collars
for which this vector field and its
return dynamics extend smoothly
to the regularized boundary.

\begin{prop}\label{gen:prop:local-positive}
The contact model~\eqref{gen:eq:model}
admits a smooth family of embedded
section collars with smooth boundary
regularizations of their area forms,
hitting maps, and original Reeb hitting
times. More precisely, let $(\ell,\vartheta)$ be the action-angle coordinates of $K$. On the covering space in the $t$-variable, set
\[
\phi=\theta-\nu t,\qquad \bar\vartheta
=\vartheta(\ell,\phi)+\nu t.
\]
The required regularized section collars are the level sets $\bar\vartheta=2\pi s$, with $s\in\R/\Z$, up to a small Reeb displacement. If $\mathcal R=0$, the hitting map from the page $0$ to the page $s$ is, in the regularized coordinates,
\begin{equation}\label{gen:eq:integrable-travel}
(t,\ell)\longmapsto
\left(t+\frac{2\pi s}{\nu+E'(\ell)},\ell\right).
\end{equation}
The construction does not perturb the
contact form or reparametrize Reeb time.
\end{prop}

\begin{proof}
We first introduce the new coordinates.
On the covering space in $t$, put
$w=e^{-i\nu t}z=\rho e^{i\phi}$, so that
$\phi=\theta-\nu t$. Apply
Lemma~\ref{gen:lem:centre} to $w$,
obtaining $\ell=\ell(w)$ and
$\vartheta=\vartheta(\ell,\phi)$.

Define the new angular variable
$\bar\vartheta=\vartheta+\nu t$.
These coordinates descend to the
original tube. Indeed, replacing
$t$ by $t+2\pi$ rotates $w$ through
$-2\pi p/n$. By the equivariance
\eqref{gen:eq:equiv}, $\vartheta$
changes by $-2\pi p/n$. Thus
$\bar\vartheta$ is unchanged modulo
$2\pi$, while $\ell$ and $G$ are
unchanged. Hence $(t,\ell,\bar\vartheta)$
are well-defined coordinates on the
punctured tube.

Let $F_0$ denote the inverse change
of coordinates, from
$(t,\ell,\bar\vartheta)$ to $(t,z)$.
Since $\theta=\phi+\nu t$, we have
\[
-\nu I\,dt+I\,d\theta
=I\,d\phi
=\ell\,d\vartheta+dG
=\ell\,d\bar\vartheta-\nu\ell\,dt+dG.
\]
Also $K(w)=E(\ell)$. Therefore
\begin{equation}\label{gen:eq:before-shift}
F_0^*\alpha=\bigl(C-\nu\ell-E(\ell)
-\widetilde{\mathcal R}\bigr)dt
+\ell\,d\bar\vartheta+d\widetilde G,
\end{equation}
where $\widetilde{\mathcal R}$ and
$\widetilde G$ denote the original
functions $\mathcal R,G$ expressed in the new coordinates.

We emphasize the regularity of these
terms. The coordinate change is smooth
in $R=\sqrt{2\ell}$ and the angular
variables. Since $\mathcal R$ is flat
at $z=0$, its transformed expression
is smooth and flat in signed $R$.
Consequently, $\widetilde{\mathcal R}$
extends smoothly as a function of
$(t,\ell,\bar\vartheta)$ to $\ell=0$,
with all transverse derivatives
vanishing there. On the other hand,
$\widetilde G$ is smooth in signed
$R$ and satisfies $\widetilde G=O(R^3)$.

We now remove the exact term
$d\widetilde G$ without changing
the contact form. Define
\[
F_1(t,\ell,\bar\vartheta)
=\varphi^{-\widetilde G(t,\ell,\bar\vartheta)}
\bigl(F_0(t,\ell,\bar\vartheta)\bigr),
\]
where $\varphi^\tau$ is the original
Reeb flow. The variable-time identity
$(\varphi^\tau)^*\alpha=\alpha+d\tau$
gives $F_1^*\alpha=F_0^*\alpha-d\widetilde G$. Hence
\begin{equation}\label{gen:eq:hat-alpha}
\widehat\alpha:=F_1^*\alpha
=\bigl(C-\nu\ell-E(\ell)
-\widetilde{\mathcal R}\bigr)dt
+\ell\,d\bar\vartheta.
\end{equation}
This expression is smooth at $\ell=0$.
To examine its dynamics, write
$\widehat\alpha=f\,dt+\ell\,d\bar\vartheta$,
where $f=C-\nu\ell-E-\widetilde{\mathcal R}$.
Its characteristic vector field, with
$t$ as time, is
\[
W=\partial_t
-\partial_{\bar\vartheta}\widetilde{\mathcal R}
  \,\partial_\ell
+\bigl(\nu+E'(\ell)
+\partial_\ell\widetilde{\mathcal R}\bigr)
  \partial_{\bar\vartheta}.
\]
The Reeb vector field is
$\widehat R=W/\Delta$, where
\[
\Delta=f-\ell f_\ell
=C-E+\ell E'
-\widetilde{\mathcal R}
+\ell\partial_\ell\widetilde{\mathcal R}.
\]
Since $m\geq2$ and
$\widetilde{\mathcal R}$ is flat,
we obtain at the boundary
\[
\widehat R|_{\ell=0}
=\frac1C
\bigl(\partial_t+\nu\partial_{\bar\vartheta}\bigr).
\]
Thus the regularized boundary is invariant,
and the angular velocity is strictly
positive because $\nu>0$.

Consider now the pages
$\bar\vartheta=2\pi s$.
Their regularized area forms are
\[
d\widehat\alpha|_{\widehat\Sigma_s}
=
\bigl(\nu+E'(\ell)
+\partial_\ell\widetilde{\mathcal R}\bigr)
\,dt\wedge d\ell.
\]
The coefficient equals $\nu>0$ at
$\ell=0$, so these area forms extend
smoothly and remain nondegenerate.
The angular velocity of $W$ is also
positive near the boundary. Smooth
dependence of the flow and the implicit
function theorem therefore give smooth
extensions of the hitting maps and
the original Reeb hitting times.

It remains to check that the pages are
smoothly embedded in the original manifold. For fixed $s$, the equation
$\bar\vartheta=2\pi s$ determines
$\phi$ smoothly as a function of
$(t,R)$, by the positivity of
$\partial_\phi\vartheta$. Since $\rho=R\,u(R,\phi)$, the original
transverse coordinate has the expansion
$z=R\,u_s(t)+O(R^2)$, where $u_s(t)\neq0$ is smooth and periodic.
Thus the initial pages extend smoothly
and are embedded up to the binding.
The displacement by the original Reeb
flow through time $-\widetilde G=O(R^3)$
preserves these properties.

Finally, suppose that $\mathcal R=0$. The characteristic equations reduce to
$d\ell/dt=0$ and $d\bar\vartheta/dt=\nu+E'(\ell)$. Therefore, the hitting map through an angular increment $2\pi s$
is exactly~\eqref{gen:eq:integrable-travel}. Since in this case $\Delta=C-E(\ell)+\ell E'(\ell)$, the corresponding original Reeb hitting time is
\[
\tau_s(\ell)=\frac{2\pi s\,
(C-E(\ell)+\ell E'(\ell))}
{\nu+E'(\ell)}.
\]
Both expressions extend smoothly
to $\ell=0$, completing the proof.
\end{proof}

\subsection{Patching to a global surface of section}
We now explain how the local collars constructed in Proposition \ref{gen:prop:local-positive} can be inserted into a given global surface of section.

There are two situations. If the original section belongs to a transverse open book whose fibration remains
transverse to the Reeb flow on the real blow-up, we can modify the entire family of pages simultaneously. For a single global surface of section, no such
boundary transversality is assumed, and a separate interpolation argument is needed.

We first consider a single section. Let $\gamma$ be a binding orbit satisfying the hypotheses of Theorem~\ref{gen:thm:definite}. We work in the local contact coordinates of \eqref{gen:eq:model}:
\[
t\in\R/(2\pi\Z),\qquad
z=x+iy=\rho e^{i\theta},\qquad
I=\rho^2/2.
\]
Here $\rho=0$ corresponds to $\gamma$, and $\nu=p/n>0$ is its rotation number in the page framing.

The local construction of
Proposition~\ref{gen:prop:local-positive}
provides smooth embedded page collars whose lifts to the real blow-up are uniformly transverse to the lifted Reeb flow. The following lemma allows us to replace the original collar by one of these collars.

\begin{lem}\label{lem:weak-collar-patching}
Suppose that the Reeb flow has the local
model~\eqref{gen:eq:model}, and let $\Sigma$ be a smooth global surface of section having $\gamma$ as a boundary component. Assume that its binding framing agrees with that of the local pages constructed in
Proposition~\ref{gen:prop:local-positive}. Then, inside any prescribed neighborhood of $\gamma$, the collar of $\Sigma$ can be replaced by one of these local pages, without changing $\Sigma$ outside the neighborhood or losing transversality in the interior. The resulting surface is again a global
surface of section, with the same binding
and framing.
\end{lem}
\begin{proof}
We first construct the modified collar
and then verify that the resulting
section remains global.

Write the original collar and the desired
collar, after the Reeb displacement of
Proposition~\ref{gen:prop:local-positive}, as graphs $\theta=b(t,\rho)$ and $\theta=c(t,\rho)$, respectively.
Such graphs exist after shrinking the tube: the inward tangent to each smooth collar has a nonzero transverse radial component, thus $(t,\rho)$ are valid collar parameters. Since the tubular chart is in the page framing and the two collars have the same framing, their angular functions admit smooth real-valued lifts $b$ and $c$ which are $2\pi$-periodic in $t$.

With $t$ as time, the characteristic
vector field of~\eqref{gen:eq:model}
has the form
\[
W=\partial_t+
B(t,\rho,\theta)\partial_\rho+
A(t,\rho,\theta)\partial_\theta,
\]
where $B=O(\rho^3)$ and  $A=\nu+O(\rho^2)$, with the same estimates for angular derivatives.
Indeed, the assumption $m\geq2$ in
\eqref{gen:eq:model} gives $K=O(|z|^4)$,
and $\mathcal R$ is flat at $z=0$.

For any graph $\theta=h(t,\rho)$, the quantity
\[
D_h=A(t,\rho,h)-h_t-B(t,\rho,h)h_\rho
\]
measures its transversality to $W$. The graph is positively transverse precisely if $D_h>0$. The original section is known to be transverse for $\rho>0$. Since $D_b(t,0)=\nu-\partial_t b(t,0)$
has positive average $\nu$, the sign of transversality is positive. Thus $D_b>0$ for $\rho>0$, although $D_b$ may vanish at $\rho=0$.

The new collar, on the other hand,
is uniformly transverse up to the
boundary. To see this explicitly,
write $\vartheta_0(\phi)=\vartheta(0,\phi)$. Before the Reeb displacement, the boundary graph $\theta=c_0(t)$ satisfies $\vartheta_0(c_0(t)-\nu t)+\nu t=2\pi s$. Differentiation gives
\[
\nu-c_0'(t)
=\frac{\nu}{\vartheta_0'(c_0(t)-\nu t)}>0.
\]
The Reeb displacement is $O(\rho^3)$,
so it does not change the boundary tangent. By compactness, after shrinking the tube there exists $d_0>0$ such that $D_c\geq d_0$.

We interpolate two collars by setting
$h=b+\chi(\rho)(c-b)$, where $\chi$ is a smooth radial cutoff, equal to one near the binding and zero near the outer boundary of the chosen tube. Using the estimates for $A$ and $B$, and the bounded derivatives of $b$ and $c$, we obtain
\begin{equation}\label{eq:collar-interpolation}
D_h\geq(1-\chi)D_b+\chi D_c
-C\bigl(\rho^2\chi+\rho^3|\chi'|\bigr),
\end{equation}
where $C>0$ is independent of the cutoff.

Choose an outer radius $\delta>0$
sufficiently small that $4C\delta^2<d_0$. We construct $\chi$ in two stages. On the inner region
$0<\rho\leq\delta/2$, let $\chi$ decrease from one to a small positive number $\eta_*>0$, while satisfying
$4C\rho^3|\chi'|\leq d_0\chi$. Such a cutoff exists because by starting the decrease sufficiently close to $\rho=0$, we can make the weighted logarithmic derivative $\rho^3|\chi'|/\chi$ arbitrarily small. Equation~\eqref{eq:collar-interpolation}
then gives $D_h\geq(1-\chi)D_b +(d_0/2)\chi>0$ throughout the inner region. On the fixed annulus $\delta/2\leq \rho\leq\delta$, the original section is uniformly transverse, say $D_b\geq d_1>0$. We decrease $\chi$ from $\eta_*$
to zero using a fixed smooth cutoff. The resulting change in $D_b$ is $O(\eta_*)$, so choosing $\eta_*$ sufficiently small preserves positivity on this annulus.

We have therefore constructed a smooth transverse collar which equals the desired collar near $\gamma$ and the original collar outside the prescribed neighborhood. The same estimates apply to
$h_s=b+s\chi(c-b)$, $0\leq s\leq1$, giving an isotopy through collars transverse in their interiors. Let $\Sigma'$ denote the modified surface. The preceding isotopy, fixed outside the binding tube, shows that the proper lifts of $\Sigma$ and $\Sigma'$ to $M_B$ represent the same relative homology class and have the same dual class $y\in H^1(M_B;\Z)$.

Choose smooth closed one-forms $\eta$ and $\eta'$ dual to the two surfaces, constructed using nonnegative normal bump functions as in the proof of Lemma~\ref{lem:bounded-return}. For either form, the circle-valued primitive has the corresponding section as a regular level. Since all interior crossings are positive, the integral over a trajectory segment differs from the number of intersections with that section by a uniformly bounded endpoint error.

Since the surfaces represent the same
relative homology class, $\eta'-\eta=dg$
for a smooth function $g:M_B\to\R$.
Compactness makes $g$ bounded, so the
two intersection counts differ by a
uniformly constant. Then every orbit outside the binding intersects both $\Sigma,\Sigma'$ infinitely often in both time directions. Together with the transversality, this proves that $\Sigma'$ is again a global surface of section.
\end{proof}

We now consider a transverse open book.
Suppose the original fibration
$\Phi:M\setminus B\to\R/\Z$ extends smoothly to $M_B$ and satisfies
$d\Phi(\overline R)>0$ everywhere,
including along the boundary. The new local pages determine a smooth phase function $\Phi_{\mathrm{new}}$ on each binding collar and satisfy $d\Phi_{\mathrm{new}}(\overline R)>0$ up to the boundary. Since the old and new phases have the same binding framing, they represent the same cohomology class on the collar. Hence there exists a smooth bounded real-valued function $g_\gamma$ satisfying $dg_\gamma =d\Phi_{\mathrm{new}}-d\Phi$ in the collar.

Choose a radial cutoff $\chi(\rho)$ equal to one near the boundary and zero outside the prescribed collar. The interpolated phase $\Phi+\chi \,g_\gamma\pmod{\Z}$ has differential
\[
(1-\chi)d\Phi+\chi\,d\Phi_{\mathrm{new}}+
g_\gamma\,d\chi.
\]
The first two terms are positive on
$\overline R$. Since $\overline R$ is tangent to the boundary, $d\rho(\overline R)=O(\rho)$. The last term is therefore bounded by $C|\rho\chi'(\rho)|$. As in Lemma \ref{lem:bounded-return}, a cutoff varying slowly in $\ln\rho$ makes this error arbitrarily small. Positivity is preserved, and the new phase agrees with $\Phi$ outside the prescribed collar.
Performing this construction in disjoint binding neighborhoods gives a smooth transverse open book. Note that the interpolation is simultaneous in the page parameter.

In either case, the regularizing coordinates of Proposition \ref{gen:prop:local-positive} are used near the binding, while the original smooth structure is retained elsewhere. The transition maps are smooth away from the binding, so these charts define a smooth regularization of the modified pages.

\subsection{Proof of the definite normal form criterion}
\label{gen:sec:formal}

\begin{proof}[Proof of Theorem~\ref{gen:thm:definite}]
Let $\gamma$ be a binding orbit satisfying the hypotheses of the theorem.
We first realize the prescribed formal
normal form by a smooth Hamiltonian
model, and then apply the local
regularization and patching results.

Write $\nu=p/n>0$, where $p,n$ are relatively prime. In transverse
Darboux coordinates $z=x+iy\in\C$, let
$I=|z|^2/2$, and denote rotation
through an angle $\delta$ by
$R_\delta(z)=e^{i\delta}z$. By assumption, after a formal symplectic conjugacy, the Taylor series of the Poincar\'e germ is
\begin{equation}\label{gen:eq:formal-interpolation}
\widehat P=R_{2\pi\nu}\circ
\exp(2\pi X_{\widehat K}),
\qquad
\widehat K\circ R_{2\pi/n}=\widehat K,
\end{equation}
where $\widehat K$ has a definite
leading term $K_{2m}$ of even degree $2m\geq4$. By Lemma~\ref{lem:borel},
the formal symplectic conjugacy can be realized by a smooth local
symplectomorphism. We work in the resulting coordinates and denote the actual smooth Poincar\'e germ by $P$. The formal Hamiltonian $\widehat K$ can also be realized by a smooth Hamiltonian $K$. Averaging this realization over the finite cyclic group generated by $R_{2\pi/n}$ gives $K\circ R_{2\pi/n}=K$ exactly, without changing its Taylor
series or its definite leading term.

Let $\varphi_K^t$ denote the Hamiltonian flow of $K$, and set $Q=R_{2\pi\nu} \circ\varphi_K^{2\pi}$. By construction, $Q$ and $P$ have the same Taylor series. Thus $F=Q^{-1}\circ P$ is a smooth symplectic germ satisfying $F(z)=z+O(|z|^\infty)$. We shall incorporate this flat
difference into the Hamiltonian isotopy, rather than discard it.

The contraction used in Lemma~\ref{lem:isotopy} provides a smooth symplectic isotopy $F_t$ from the identity to $F$, for $0\leq t\leq2\pi$,
which is constant near both endpoints and satisfies $F_t(z)=z+O(|z|^\infty)$
uniformly in $t$. Its normalized generating Hamiltonian $e_t$ is flat
at $z=0$ and vanishes near $t=0$ and $t=2\pi$.

Next, define $\mathcal P_t^0
=R_{\nu t}\circ\varphi_K^t$. This is a symplectic isotopy from the identity to $Q$. Its generating Hamiltonian is
\[
H_t(z)=\nu I+K(e^{-i\nu t}z).
\]
Because $K$ is invariant under $R_{2\pi/n}$, the Hamiltonian $H_t$ is $2\pi$-periodic in $t$. Now set
$\mathcal P_t=\mathcal P_t^0\circ F_t$.
Its endpoint is $\mathcal P_{2\pi}=Q\circ F=P$. The Hamiltonian composition formula shows that $\mathcal P_t$ is generated by
\[
H_t(z)+e_t((\mathcal P_t^0)^{-1}z)
=\nu I+K(e^{-i\nu t}z)+\mathcal R(t,z).
\]
Here $\mathcal R$ is smooth, $2\pi$-periodic in $t$, and flat at $z=0$ with all its derivatives. Thus the flat difference between the actual germ and its formal normal form has been retained.

It remains to realize this Hamiltonian isotopy by coordinates for the original Reeb flow.

Let $\Psi_t$ be the transverse isotopy determined by the original Reeb flow, in the conjugated Darboux coordinates. Both
$\Psi_t$ and $\mathcal P_t$ start at the identity and end at the same Poincar\'e germ $P$. Their linear paths represent
the same lifted rotation class, namely the page-relative class with rotation number $\nu$. Consequently, the family
$\mathcal C_t=\Psi_t\circ\mathcal P_t^{-1}$ extends periodically in $t$.
Its linear part has zero framing winding, so it defines a tubular coordinate change preserving the prescribed binding framing.

Applying the tubular construction
in the proof of Proposition \ref{prop:normalform}, with this prescribed isotopy, gives coordinates $(t,z)$ in which the original $d\alpha$ is the exterior derivative of
\[
\widehat \alpha
=\bigl(C-\nu I-K(e^{-i\nu t}z)
-\mathcal R(t,z)\bigr)dt+\lambda_0,
\qquad C=\frac{T}{2\pi},
\]
where $T$ is the period of $\gamma$. The difference between the two contact primitives is a closed one-form with zero period on the core. It is therefore $dg$ for a smooth periodic function
$g=O(|z|^2)$. As in Proposition \ref{prop:normalform}, displacing the coordinates by Reeb time $-g$ removes this exact term. Finally, we obtain precisely the contact model \eqref{gen:eq:model}, without perturbing the original contact form or changing Reeb time.

Proposition~\ref{gen:prop:local-positive}
now gives smooth local page collars
whose area forms, hitting maps, and original Reeb hitting times extend smoothly to their regularized boundaries. By Lemma~\ref{lem:weak-collar-patching}, these collars can be inserted into the original global section
inside any prescribed neighborhood
of $\gamma$, preserving the binding,
its framing, and the global section property. If the hypotheses hold at every
binding component, the same construction is performed in disjoint neighborhoods, giving a smooth regularization of the
entire modified section.

Finally, if the original section belongs to a transverse open book whose phase extends smoothly to $M_B$ and satisfies
$d\Phi(\overline R)>0$ everywhere, the phase interpolation described above modifies the whole family simultaneously. This gives the claimed smooth open-book regularization, including the original Reeb hitting times.
\end{proof}

Corollary~\ref{thm:page-regularization}
is the special case in which $K_{2m}=aI^m$, with $a\neq0,m\geq 2$. For a resonance of exact order $n\geq5$, a nonzero first Birkhoff twist coefficient gives $K=aI^2+O(|z|^5)$, so the criterion applies. At resonance of order $n=3$, the criterion applies if the cubic resonant Hamiltonian term vanishes and the quartic term is a nonzero multiple of $I^2$. More generally, the theorem requires the first nonzero homogeneous term of the resonant Hamiltonian to have even degree and be definite. In particular, it does not cover a nonzero cubic resonant term.

\section{Examples beyond formal central symmetry}
\label{sec:examples}

\subsection{A quintic resonance}
\label{sec:fifth-example}
We construct a contact form on the tight three-sphere admitting a disk-like global surface of section whose binding is not formally centrally symmetric. Consequently, quadratic regularization fails at order $C^2$. Nevertheless,
a different choice of pages admits a smooth regularization, without changing the contact form or the Reeb time.

\begin{thm}\label{thm:quintic-example}
There exists a smooth contact form on the tight three-sphere with a disk-like global surface of section whose binding germ is not formally centrally symmetric and admits no $C^2$ quadratic regularization. Nevertheless, modifying the pages only in an arbitrarily small neighborhood of the binding gives a smooth page regularization preserving
the original Reeb time.
\end{thm}

\begin{proof}
We first construct the local model and identify the formal obstruction. We then regularize its pages using action-angle coordinates and finally extend the construction to the tight three-sphere.

\smallskip
\noindent
\emph{1. The local model and its resonance.}

Let $t\in\R/(2\pi\Z)$ parametrize the binding, and let $z=x+iy=\rho e^{i\theta}$ be a transverse complex coordinate. Write $I=\rho^2/2$, so that the standard transverse Liouville form is $\lambda_0=I\,d\theta$. Fix $a>0$, $\eps\ne0$, and $C>0$. Near the binding consider
\begin{equation}\label{ex5:eq:alpha}
\alpha=(C-F_t)\,dt+I\,d\theta,
\qquad
F_t(z)=\frac15I+aI^2+
\frac{\eps}{5}\Rea(e^{-it}z^5).
\end{equation}
The binding is the orbit $\{z=0\}$,
whose Reeb period is $2\pi C$. With $t$ as time, the characteristic vector field is $W=\partial_t+X_{F_t}$, where $\iota_{X_{F_t}}\omega_0=-dF_t$. A direct calculation gives
\[
\begin{aligned}
\alpha(W)&=C+aI^2+\frac{3\eps}{10}\rho^5\cos(5\theta-t),\\
d\theta(W)&=\frac15+2aI+\eps\rho^3\cos(5\theta-t).
\end{aligned}
\]
Both expressions are positive on a
sufficiently small tube. In particular,
the angular pages $\theta=\mathrm{const}$
are transverse to the Reeb flow.
The linear transverse dynamics has
rotation number $\nu=1/5$ in this framing.

To compute the Poincar\'e germ, introduce
the rotating coordinate $w=e^{-it/5}z$.
In this coordinate, the transverse
equation becomes autonomous, with
Hamiltonian
\[
K(w)=\frac a4|w|^4+\frac{\eps}{5}\Rea(w^5).
\]
Indeed, using $\dot w=2i\partial_{\bar w}K$, we obtain $\dot w=ia|w|^2w+i\eps\bar w^4$. Let $\varphi_K^t$ denote the Hamiltonian flow of $K$, and put $\zeta=e^{2\pi i/5}$. Returning to the original coordinate $z=e^{it/5}w$, the Poincar\'e germ after one period of the binding is
\begin{equation}\label{ex5:eq:P}
\begin{aligned}
P(z)=\zeta\varphi_K^{2\pi}(z)=\zeta z+2\pi ia\zeta|z|^2z+2\pi i\eps\zeta\bar z^4+O(|z|^5).
\end{aligned}
\end{equation}

We claim that $P$ is not formally
conjugate to an odd germ. Suppose by contradiction that a formal symplectic conjugacy $\chi$ satisfies $P\circ\chi=\chi\circ Q$, with
$Q(-z)=-Q(z)$. Absorbing the linear
part of $\chi$ into the odd target, we may assume $\chi(z)=z+\chi_2(z)+\chi_3(z)+\cdots$, where $\chi_j$ is homogeneous of degree $j$. Since $Q$ is odd, its quadratic term vanishes. Comparing degree-two terms gives
\[
\chi_2(\zeta z)-\zeta\chi_2(z)=0.
\]
There are no quadratic resonances
for a primitive fifth root of unity,
so $\chi_2=0$. At degree four, a cubic coordinate change has no contribution because both $P$ and $\chi$ have no quadratic terms. The only possible change in the quartic term is therefore given by the homological operator
$\chi_4\mapsto \chi_4(\zeta z)-\zeta\chi_4(z)$. For the monomial $\bar z^4$, this operator vanishes, since
$\zeta^{-4}=\zeta$. Thus the nonzero
coefficient $2\pi i\eps\zeta$ of $\bar z^4$ in~\eqref{ex5:eq:P} cannot be eliminated. Consequently, $P$ is not formally centrally symmetric. In particular, Theorem~\ref{thm:finite} excludes a $C^2$ quadratic regularization.

\smallskip
\noindent\emph{2. Smooth regularization by action-angle coordinates.}
The leading homogeneous term of $K$ is
$aI^2=a|w|^4/4$, which is positive
definite. We may therefore apply
Lemma~\ref{gen:lem:centre} to $K$. Let $(\ell,\vartheta)$ be the resulting
action-angle coordinates. Here $\ell$
is the area enclosed by a level of $K$,
divided by $2\pi$, and $K=E(\ell)$, with $E$ smooth at zero.

We first compute the expansion of $E$.
Introduce an auxiliary parameter $q>0$
by considering the level $K=a\,q^4/4$. Write this level curve as $\rho=q\,u(q,\phi)$, where $w=\rho e^{i\phi}$. Set $b=4\eps/(5a)$. The level equation
becomes
\[
u^4+b\,q\,u^5\cos5\phi=1.
\]
Solving successively in powers of $q$
gives
\[
u=1-\frac b4q\cos5\phi
+\frac{7b^2}{32}q^2\cos^25\phi
+O(q^3).
\]
Since $\ell$ is the enclosed area
divided by $2\pi$, the polar area
formula gives
\[
\ell(q)=\frac{q^2}{4\pi}
\int_0^{2\pi}u(q,\phi)^2\,d\phi
=\frac{q^2}{2}+\frac{b^2q^4}{8}
+O(q^6).
\]
Inverting this expansion gives
$q^2=2\ell-b^2\ell^2+O(\ell^3)$.
Consequently,
\begin{equation}\label{ex5:eq:adapted-energy}
E(\ell)=\frac a4q^4
=a\ell^2-\frac{16\eps^2}{25a}\ell^3
+O(\ell^4).
\end{equation}
The smoothness of $E$ to all orders
follows from Lemma~\ref{gen:lem:centre},
independently of this expansion.

We now describe the new pages. Recall that $\phi=\theta-t/5$. Define the new angular coordinate
\[
\bar\vartheta
=\vartheta(\ell,\phi)+\frac t5.
\]
Although $w=e^{-it/5}z$ is defined only on the covering space in $t$, the coordinates $\ell$ and $\bar\vartheta$ descend to the original tube. Indeed, $K$ is invariant under rotation by $2\pi/5$, and the action-angle coordinates satisfy
$\vartheta(\ell,\phi+2\pi/5)
=\vartheta(\ell,\phi)+2\pi/5$.

By the exact action-angle identity
\eqref{gen:eq:exact-action}, $I\,d\phi=\ell\,d\vartheta+dG$, where $G$ is smooth in the signed radial variable $R=\sqrt{2\ell}$ and satisfies $G=O(R^3)$. Using $d\theta=d\phi+dt/5$ and $d\vartheta=d\bar\vartheta-dt/5$,
we obtain
\[
\alpha=\left(C-\frac15\ell-E(\ell)\right)dt+\ell\,d\bar\vartheta+dG.
\]

Let $F_0$ denote this change of
coordinates. We remove the exact term $dG$ by displacing the coordinates along the original Reeb flow. More precisely, set $F_1=\varphi^{-G}\circ F_0$, where $\varphi^\tau$ denotes the original Reeb flow. The variable-time identity gives $F_1^*\alpha=F_0^*\alpha-dG$. Thus the resulting contact form is
\begin{equation}\label{ex5:eq:adapted}
\widehat\alpha=
\left(C-\frac15\ell-E(\ell)\right)dt
+\ell\,d\bar\vartheta,
\qquad
E(\ell)=a\ell^2-
\frac{16\eps^2}{25a}\ell^3
+O(\ell^4).
\end{equation}

This expression is smooth at $\ell=0$.
Its characteristic vector field, with $t$ as time, is $W=\partial_t+
(1/5+E'(\ell))\partial_{\bar\vartheta}$.
The corresponding Reeb vector field is
\[
\widehat R=\frac{\partial_t+
(1/5+E'(\ell))\partial_{\bar\vartheta}}
{C-E(\ell)+\ell E'(\ell)}.
\]
In particular, the angular velocity is positive near $\ell=0$.

The new pages are the surfaces
$\bar\vartheta=2\pi s$,
$s\in\R/\Z$. Their area form is
\[
d\widehat\alpha|_{\widehat\Sigma_s}
=\left(\frac15+E'(\ell)\right)
dt\wedge d\ell.
\]
It extends smoothly and is nonvanishing at $\ell=0$. Since $\ell$ is constant along the flow, the hitting map from
the page $s=0$ to the page $s$ is
\begin{equation}\label{ex5:eq:travel}
\begin{aligned}
\psi_s(t,\ell)=\left(t+\frac{2\pi s} {1/5+E'(\ell)},\ell\right),\qquad
\tau_s(\ell)=\frac{2\pi s\,(C-E(\ell)+\ell E'(\ell))}{1/5+E'(\ell)}.
\end{aligned}
\end{equation}
Here $\tau_s$ is the original Reeb hitting time. Both expressions extend smoothly to $\ell=0$.

We emphasize why this does not
contradict the obstruction proved above. The action-angle coordinate change is smooth on the real blow-up, but need not be smooth in Cartesian coordinates at the transverse origin. Indeed, at $t=0$, the preceding expansion gives
\[
\begin{aligned}
\sqrt{2\ell}=\rho+\frac{\eps}{5a}\rho^2
   \cos5\theta+O(\rho^3),\qquad
\vartheta=\theta-\frac{3\eps}{25a}\rho
   \sin5\theta+O(\rho^2).
\end{aligned}
\]
Consequently, setting $Z=\sqrt{2\ell} \,e^{i\vartheta}$, we obtain
\begin{equation}\label{ex5:eq:nonsmooth}
Z=z+\frac{\eps}{25a}\rho^2
\left(e^{6i\theta}+4e^{-4i\theta}\right)
+O(\rho^3).
\end{equation}
The change $z\mapsto Z$ is $C^1$ but not $C^2$ at $z=0$. Indeed, the displayed term of degree two is not a homogeneous
quadratic polynomial in $(x,y)$. On each individual page, however, the coordinates are smooth in the signed radial variable $R=\sqrt{2\ell}$. Thus the regularization is smooth as a page regularization, but is not quadratic in the sense of Definition~\ref{def:open-book-regularization}.

\smallskip
\noindent
\emph{3. Extension to the tight three-sphere.}
Now we construct a global contact form on the tight three-sphere realizing this local model. Write $S^3= \{(z_1,z_2)\in\C^2:|z_1|^2+|z_2|^2=1\}$, and introduce toric coordinates
\[
J=\frac{|z_2|^2}{2}\in[0,\frac12],
\qquad t=\arg z_1,\qquad
\theta=\arg z_2.
\]
The circle $\{J=0\}$ is our binding.
At $J=1/2$ the $t$-circle collapses,
whereas at $J=0$ the $\theta$-circle
collapses. In particular, the angular
pages $\theta=\mathrm{const}$ are disks
bounded by $\{J=0\}$.

Fix $\nu=1/5$ and $a>0$, and choose
$C=\nu/2+a/4$. We first consider
\[
\alpha_0=(C-\nu J-aJ^2)dt+J\,d\theta.
\]
The identity $C-\nu J-aJ^2
=(1/2-J)\bigl(\nu+a(1/2+J)\bigr)$ shows that $\alpha_0$ extends smoothly across $J=1/2$, since $1/2-J=|z_1|^2/2$. It is also smooth at $J=0$, where $J\,d\theta$ is the standard smooth Liouville form in the $z_2$-plane. A direct calculation gives
\[
\alpha_0\wedge d\alpha_0
=(C+aJ^2)\,dt\wedge dJ\wedge d\theta,
\]
which is positive in the interior and extends as a positive contact volume form across both cores. Moreover, decreasing $a$ to zero, and then varying $\nu$ from $1/5$ to $1$ gives a path of contact forms ending at the standard contact form on $S^3$. Hence $\ker\alpha_0$ is tight.

Choose a smooth cutoff $\chi:[0,1/2] \to[0,1]$ equal to one near $J=0$ and zero outside an arbitrarily small
binding neighborhood. Define
\[\begin{aligned}
K_\chi=aJ^2+\frac{\eps}{5}\chi(J)
   \Rea(e^{-it}z_2^5),\qquad
\alpha=(C-\nu J-K_\chi)dt+J\,d\theta.
\end{aligned}\]
We now choose $\eps\ne0$ sufficiently small. Near $J=0$, $\alpha$ agrees exactly with the local form \eqref{ex5:eq:alpha}, with $z=z_2$ and $I=J$. Near $J=1/2$ the perturbation
vanishes, so $\alpha=\alpha_0$. Thus $\alpha$ is smooth on $S^3$. Its contact coefficient is $C-K_\chi+ J\partial_JK_\chi$. For sufficiently small $|\eps|$, this remains positive throughout the toric region. Hence $\alpha$ is contact. The straight-line
deformation from $\alpha_0$ to $\alpha$ remains contact, so $\ker\alpha$ is tight.

The characteristic angular velocity
is $d\theta/dt=\nu+\partial_JK_\chi$. Since the perturbation is small, this quantity is positive on $0\leq J\leq 1/2$. The Reeb flow is also positively transverse to the angular disks at their interior centers on the other core. Consequently, the angular disks form a global surface-of-section family, with binding $\{J=0\}$.

It remains to globalize the action-angle regularization. In the rotating coordinate $w=e^{-it/5}z_2$, the Hamiltonian $K_\chi$ becomes autonomous:
\[
K_\chi(w)=\frac a4|w|^4+
\frac{\eps}{5}\chi(|w|^2/2)\Rea(w^5).
\]
It is invariant under rotation by $2\pi/5$. For sufficiently small $|\eps|$, it is strictly increasing in $J=|w|^2/2$, so its regular levels are
star-shaped circles.

The action-angle construction therefore extends over $0<J<1/2$. Outside the support of $\chi$, the Hamiltonian is
simply $aJ^2$. Its level sets are circles, and the action-angle coordinates satisfy $\ell=J$, $\vartheta=\phi$, and $G=0$. It follows that $\bar\vartheta=\theta$ outside the chosen binding neighborhood, and the Reeb displacement used to eliminate $dG$ is the identity there. Thus the new pages agree exactly with the original angular disks outside that neighborhood. Near the binding, the regularized
contact form is precisely
\eqref{ex5:eq:adapted}, and the area forms, hitting maps and original Reeb hitting times extend smoothly by
\eqref{ex5:eq:travel}. For the fixed contact form $\alpha$, Theorem \ref{gen:thm:definite} also allows such modification to be confined to any smaller prescribed neighborhood of $\gamma$.

We have therefore obtained a disk-like global surface of section on the tight three-sphere which admits smooth Reeb-time page regularization after an arbitrarily small collar modification, although its binding admits no $C^2$
quadratic regularization.
\end{proof}

\subsection{A cubic resonance obstructing page regularization}
\label{sec:cubic-obstruction}
We now introduce an example where the failure of formal central symmetry produces an obstruction not only to quadratic regularization, but also to regularization of a single page, even after changing the page near the binding.
The obstruction is dynamical. We shall show that the area of points remaining near the binding for $N$ returns decays as $O(N^{-2})$. This is incompatible with the behavior of a $C^2$ area-preserving diffeomorphism fixing the boundary, for which the corresponding area is bounded below by $c/N$.

\medskip
\noindent\textit{1. The local cubic model.}
Let $t\in\R/(2\pi\Z)$ parametrize a periodic orbit $\gamma$, and let $z=x+iy=\rho e^{i\theta}$ be a complex coordinate transverse to $\gamma$. Set $I=\rho^2/2$ and fix $C,\eps>0$. Consider the contact form
\begin{equation}\label{gen:eq:cubic-alpha}
\alpha=\left(C-\frac13I
-\frac{\eps}{3}\Rea(e^{-it}z^3)\right)dt
+I\,d\theta.
\end{equation}
The binding is $\gamma=\{z=0\}$, with Reeb period $2\pi C$. We distinguish the coordinate $t$ from the original Reeb time.

Using $t$ as the time variable, the characteristic vector field is
\begin{equation}\label{gen:eq:cubic-W}
W=\partial_t+
\eps\rho^2\sin(3\theta-t)\partial_\rho+
\left(\frac13+\eps\rho\cos(3\theta-t)\right)\partial_\theta.
\end{equation}
The Reeb field is $R_\alpha=W/\alpha(W)$, where $\alpha(W)=C+ (\eps/6)\rho^3\cos(3\theta-t)>0$ on a sufficiently small tube. Since $d\theta(W)=1/3+O(\rho)>0$, the angular
pages $\theta=\mathrm{const}$ are transverse to the flow. Their lifts to the real blow-up are transverse to the boundary flow as well. At $\rho=0$, an angular increment of $2\pi$ takes $t$-time $6\pi$, or Reeb time $6\pi C$. The resulting boundary return map is the
identity, since $t$ is taken modulo $2\pi$.

To analyze the transverse dynamics, introduce the rotating coordinate $w=e^{-it/3}z$ on the covering space in $t$. The equation becomes autonomous:
\begin{equation}\label{gen:eq:cubic-autonomous}
K(w)=\frac{\eps}{3}\Rea(w^3),
\qquad \dot w=i\eps\bar w^2.
\end{equation}
Here $K$ is the Hamiltonian for the
transverse dynamics in the coordinate $w$. Although $w$ is defined on the covering space, the function
$K=\frac{\eps}{3}\rho^3\cos(3\theta-t)$
is single-valued on the original tube
and is a first integral of $W$.

Let $\varphi_K^t$ denote the flow of
\eqref{gen:eq:cubic-autonomous}. With
$\zeta=e^{2\pi i/3}$, the transverse
Poincar\'e germ is
\[
P(z)=\zeta\varphi_K^{2\pi}(z)
=\zeta z+2\pi i\eps\zeta\bar z^2
+O(|z|^3).
\]
The quadratic term $\bar z^2$ is resonant: the homological operator
$\chi_2\mapsto\chi_2(\zeta z)-\zeta\chi_2(z)$ vanishes on this monomial, since $\zeta^{-2}=\zeta$. Thus this term cannot be removed by formal symplectic conjugacy. In particular, the binding is not even $1$-centrally symmetric, and Theorem \ref{thm:finite} excludes $C^1$ quadratic regularization.

We shall prove the stronger obstruction
to page regularization.

\begin{thm}[Obstruction after changing the page]\label{thm:cubic-example}
Suppose a Reeb flow agrees with
\eqref{gen:eq:cubic-alpha} near a periodic orbit $\gamma$. Then there is no smooth global surface of section having $\gamma$ as a boundary component and the same binding framing as the angular pages admits a $C^2$ page regularization. Moreover, no smooth modification of an angular page near $\gamma$, preserving its binding and framing, admits such a regularization. This conclusion allows arbitrary regularizing homeomorphisms as in Definition~\ref{def:page-regularization}.
\end{thm}

The proof uses two estimates, one for the
cubic flow and one for arbitrary $C^2$
area-preserving maps.

For a map $f$ and a set $U$, write
\[
\mathcal E_N(f,U)
=\{x\in U:f^j(x)\in U,\ 0\leq j\leq N\}.
\]
Thus $\mathcal E_N(f,U)$ consists of points which remain in $U$ for the first $N$ iterates of $f$.

\begin{lem}\label{gen:lem:cubic-time}
For every $E\neq0$, each connected branch
of the level $K=E$ of
\eqref{gen:eq:cubic-autonomous} has total
traveling time at most $C_1|E|^{-1/3}$,
where $C_1>0$ depends only on $\eps$.
\end{lem}

\begin{proof}
Write $w=\rho e^{i\phi}$. Since $K=(\eps/3)\rho^3\cos3\phi$, the level
$K=E\neq0$ satisfies $\rho^3\cos3\phi=3E/\eps$. The angular equation is
$\dot\phi=\eps\rho\cos3\phi=3E/\rho^2$.
Consequently, a branch of this level is described by
\[
\rho(\phi)=\left(\frac{3|E|}
{\eps|\cos3\phi|}\right)^{1/3},
\]
where $\phi$ varies between two
successive zeros $\phi_-$ and $\phi_+$ of $\cos3\phi$, with the sign of
$\cos3\phi$ equal to the sign of $E$. The total traveling time along this
branch is
\[
(\eps^2|3E|)^{-1/3}\int_{\phi_-}^{\phi_+}
|\cos3\phi|^{-2/3}\,d\phi.
\]
The integral is finite because the zeros of $\cos3\phi$ are simple and $2/3<1$. This proves the estimate.
\end{proof}

The following lemma gives the opposite
estimate for smooth area-preserving
dynamics near a fixed boundary.

\begin{lem}\label{gen:lem:escape-lower}
Let $f$ be a $C^2$ diffeomorphism of
a compact surface with boundary,
preserving a $C^2$ nonvanishing area
form. Suppose $f$ fixes a boundary
component pointwise. Then, for every sufficiently small fixed collar $U$ of that component, there exists $c>0$ such that
\begin{equation}\label{gen:eq:lower}
\operatorname{area}(\mathcal E_N(f,U))
\geq\frac{c}{N}
\end{equation}
for all sufficiently large $N$. The same conclusion holds in a fixed collar rectangle over a compact subarc whenever $f$ fixes an open boundary arc pointwise.
\end{lem}

\begin{proof}
Choose local area coordinates $(s,r)$,
with $r\geq0$, the boundary given by
$r=0$, and area form $ds\wedge dr$. Write $f(s,r)=(S(s,r),Q(s,r))$. Since $f(s,0)=(s,0)$, we have $S_s(s,0)=1$ and $Q_s(s,0)=0$. Area preservation implies $\det Df=1$, hence $Q_r(s,0)=1$. By the $C^2$ regularity of $f$,
\[
|S(s,r)-s|\leq Cr,
\qquad
|Q(s,r)-r|\leq Cr^2
\]
on a sufficiently small collar.

Fix a small constant $c_0>0$ and consider the initial points satisfying
$0<r_0<c_0/N$. Let $f^j(s_0,r_0) :=(s_j,r_j)$ for every $j\in \Z$. As long as $r_j\leq2c_0/N$, we have $|r_{j+1}-r_j|\leq4Cc_0^2/N^2$. Summing over at most $N$ iterates gives
\[
r_j\leq\frac{c_0+4Cc_0^2}{N}
\leq\frac{2c_0}{N},
\]
provided $c_0$ is sufficiently small.
Thus these points remain in the collar for at least $N$ iterates. Their initial area is bounded below by $c/N$, proving the first assertion.

For a fixed boundary arc, we choose a smaller initial longitudinal interval.
The total displacement in $s$ during
$N$ iterates is at most $2Cc_0$. Taking $c_0$ much smaller than the distance to the ends of the larger interval keeps the orbit in the prescribed rectangle. The same area estimate follows.
\end{proof}

\begin{rem}\label{gen:rem:invariant}
The survivor set $\mathcal E_N(f,U)$
is preserved under conjugacy, with the corresponding change of $U$. If the conjugacy preserves the interior area forms, its area is also preserved. Thus the preceding estimate can obstruct regularization without any differentiability assumption on the conjugacy at the boundary.
\end{rem}

We first apply these lemmas to the
original angular page.
\begin{prop}\label{prop:cubic-example}
Let $\Sigma_0=\{\theta=0\}$ be the angular page of the cubic model \eqref{gen:eq:cubic-alpha}, and let
$\psi:\Int\Sigma_0\to\Int\Sigma_0$ be its first-return map. For $\delta>0$, set
$U_\delta=\{(t,\rho)\in\Sigma_0: 0<\rho<\delta\}$. Denote by
\[
\mathcal E_N(\psi,U_\delta)=\{x\in U_\delta: \psi^j(x)\in U_\delta,\ 0\leq j\leq N\}
\]
the set of points remaining in $U_\delta$ for at least $N$ successive returns. Then, for sufficiently small $\delta>0$, there exists $C_2>0$ such that
\begin{equation}\label{gen:eq:cubic-upper}
\mu\bigl(\mathcal E_N(\psi,U_\delta)\bigr)
\leq \frac{C_2}{N^2},
\end{equation}
for all sufficiently large $N$, where
$\mu=d\alpha|_{\Sigma_0}$ is the invariant area form. Consequently, the return map on the fixed angular
page admits no $C^2$ page regularization.
\end{prop}

\begin{proof}
We first relate the number $N$ of returns to the first integral $K$. Recall that, with $t$ as time, the characteristic
equations~\eqref{gen:eq:cubic-W} give
\[
\frac{d\theta}{dt}=\frac13+O(\rho),
\qquad \left|\frac{d\rho}{dt}\right|\leq\eps\rho^2.
\]
Choose $\delta>0$ sufficiently small that
$1/4\leq d\theta/dt\leq1/2$ on $\rho\leq2\delta$. The radial estimate then ensures, after decreasing $\delta$ if necessary, that every trajectory
starting in $U_\delta$ remains in $\rho<2\delta$ until its next return to $\Sigma_0$. Since a return corresponds to an angular increment of $2\pi$, its duration in the coordinate $t$ lies between $4\pi$ and $8\pi$.

Let $x\in\mathcal E_N(\psi,U_\delta)$. All $N$ consecutive trajectory segments between its successive returns remain in
$\rho<2\delta$. Together they form a
trajectory segment of $t$-duration at least $4\pi N$, entirely contained in the local cubic model. Recall that, in the rotating coordinate $w=e^{-it/3}z$, the function $K(w)=(\eps/3)\Rea(w^3)$ is constant along the trajectory. If $K(x)\neq0$, Lemma~\ref{gen:lem:cubic-time} bounds the total traveling time along its level branch by $C_1|K(x)|^{-1/3}$. Hence $4\pi N\leq C_1|K(x)|^{-1/3}$, which gives $|K(x)|\leq C_3N^{-3}$ for a constant $C_3>0$. The inequality is immediate when $K(x)=0$. Thus, putting $a_N=C_3N^{-3}$, we have
\[
\mathcal E_N(\psi,U_\delta)
\subset\{x\in U_\delta:|K(x)|\leq a_N\}.
\]

We now estimate the area of this set.
On $\Sigma_0=\{\theta=0\}$, the coordinates are $(t,\rho)$, with $t\in\R/(2\pi\Z)$. The first integral and the invariant area form are
\[
K(t,\rho)=\frac{\eps}{3}\rho^3\cos t,
\qquad
\mu=\left(\frac{\rho}{3}
+\eps\rho^2\cos t\right)dt\wedge d\rho.
\]
For sufficiently small $\delta$, the area
density is comparable with $\rho$.
Therefore, for some $C>0$,
\[
\mu\bigl(\mathcal E_N(\psi,U_\delta)\bigr)
\leq C\int_{\{|K|\leq a_N\}\cap U_\delta}
\rho\,dt\,d\rho.
\]

For each fixed $t$, the condition
$|K(t,\rho)|\leq a_N$ implies
\[
\rho\leq
\min\left\{\delta,
\left(\frac{3a_N}{\eps|\cos t|}\right)^{1/3}
\right\},
\]
with the obvious interpretation when
$\cos t=0$. Integrating first in $\rho$, we obtain
\[
\begin{aligned}
\mu\bigl(\mathcal E_N(\psi,U_\delta)\bigr)
&\leq C'\int_0^{2\pi}
\min\left\{\delta^2,
\left(\frac{3a_N}{\eps|\cos t|}\right)^{2/3}
\right\}dt\\
&\leq C''a_N^{2/3}
\int_0^{2\pi}|\cos t|^{-2/3}\,dt\\
&\leq C_2N^{-2}.
\end{aligned}
\]
The integral is finite because the zeros
of $\cos t$ are simple and $2/3<1$.
This proves~\eqref{gen:eq:cubic-upper}.

It remains to deduce the obstruction
to regularization. The first-return map $\psi$ extends continuously to $\partial\Sigma_0$ as the identity. Indeed, at $\rho=0$ the angular velocity is $1/3$, so one return takes $t$-time $6\pi$, which fixes $t$ modulo $2\pi$.
Suppose that the fixed page admitted
a $C^2$ regularization. Let
$\kappa:\widehat\Sigma_0\to\Sigma_0$
be the regularizing homeomorphism. By definition, the conjugated map
$\widehat\psi=\kappa^{-1}\circ\psi\circ \kappa$ extends as a $C^2$ diffeomorphism
preserving the nonvanishing area form
$\widehat\mu=\kappa^*\mu$. Moreover, $\widehat\psi$ fixes the boundary pointwise. Choose a sufficiently small fixed collar $\widehat U$ of
$\partial\widehat\Sigma_0$ whose interior is mapped into $U_\delta$. By Lemma~\ref{gen:lem:escape-lower}, there exists $c>0$ such that
\[
\widehat\mu\bigl(
\mathcal E_N(\widehat\psi,\widehat U)
\bigr)\geq\frac{c}{N}
\]
for all sufficiently large $N$. Since $\kappa$ conjugates the return maps and preserves the interior area, the image of this survivor set is contained in $\mathcal E_N(\psi,U_\delta)$ and has the same area. Consequently,
\[
\frac{c}{N}\leq \mu\bigl(\mathcal E_N(\psi,U_\delta)\bigr)
\leq\frac{C_2}{N^2},
\]
which is impossible for large $N$. Hence the fixed angular page admits no $C^2$ regularization.
\end{proof}

We now show that changing the page cannot remove this obstruction. Let $\Sigma$ be any smooth global surface of section with the same binding component $\gamma$ and the same framing as the angular page. Near $\gamma$, write its collar as a graph $\theta=b(t,\rho)$,
where $b$ is smooth and has a real $2\pi$-periodic lift in $t$. Write $b_0(t)=b(t,0)$.

For a graph $\theta=b(t,\rho)$,
transversality to $W$ is measured by
\[
D_b=\frac13-b_t+\eps\rho\cos(3b-t)
-\eps\rho^2b_\rho\sin(3b-t).
\]
Since $\Sigma$ is a positive section,
$D_b>0$ for $\rho>0$. At the boundary this gives $c(t):=1/3-b_0'(t)\geq0$.
The average of $c$ over one period
is $1/3$, because $b_0$ is periodic.
Hence $c$ is strictly positive on
some nonempty open arc $A$. We shall work near a compact subarc of $A$. There the original section is already uniformly transverse at the boundary.

\begin{lem}\label{gen:lem:changed-boundary}
Let $A_1$ be a compact subarc of $A$. For all sufficiently small $\rho$, the first-return map of the modified page near $A_1$ extends continuously to $\rho=0$ as the identity. Its return time in the coordinate $t$ satisfies $\tau_t(t,\rho)=6\pi+O(\rho)$ uniformly for $t\in A_1$.
\end{lem}

\begin{proof}
Fix a boundary point $t_0\in A_1$. At $\rho=0$, the angular motion is $\theta(t_0+\tau)=b_0(t_0)+\tau/3$. Thus the angular displacement relative to the page is
\[\begin{aligned}
\Theta(\tau;t_0)=\frac{\tau}{3}
-b_0(t_0+\tau)+b_0(t_0)
=\int_{t_0}^{t_0+\tau}c(t)\,dt.
\end{aligned}\]
Since $c\geq0$, this function is nondecreasing. Moreover, $\Theta(6\pi;t_0)=2\pi$, because $b_0$ is $2\pi$-periodic. As $c(t_0)>0$, the displacement is strictly increasing near $\tau=0$ and $\tau=6\pi$. Consequently,
$0<\Theta(\tau;t_0)<2\pi$ for $0<\tau<6\pi$. Thus the first boundary return occurs at $\tau=6\pi$.

The crossing is transverse because $c(t_0)>0$. Smooth dependence of the flow
on the initial condition and the implicit function theorem give a nearby return at $6\pi+O(\rho)$, uniformly on $A_1$. No earlier return occurs for
sufficiently small $\rho$. Since $t$ is taken modulo $2\pi$, the boundary return map fixes each point of $A_1$.
\end{proof}

\begin{proof}[Proof of Theorem~\ref{thm:cubic-example}]
Choose a compact subarc $A_1\subset A$
and a sufficiently small collar rectangle
$U=\{t\in A_1,\ 0<\rho<\delta\}$ on the modified page. We shall prove that its survivor sets satisfy the same upper bound as in~\eqref{gen:eq:cubic-upper}.

On the graph $\theta=b(t,\rho)$, put $\eta(t,\rho)=3b(t,\rho)-t$. The first integral becomes  $K=(\eps/3)\rho^3\cos\eta$. Moreover,
$\partial_t\eta(t,0)=-3c(t)$. Since $c>0$ on $A_1$, after shrinking the rectangle there is $c_0>0$ such that $|\partial_t\eta|\geq c_0$. A direct restriction of $d\alpha$ to the modified page gives
\begin{equation}\label{gen:eq:changed-area}
d\alpha|_\Sigma
=\rho\left(\frac13-b_t+\eps\rho\cos\eta
-\eps\rho^2b_\rho\sin\eta\right) dt\wedge d\rho.
\end{equation}
The coefficient in parentheses tends to $c(t)>0$ as $\rho\to0$. Thus the area density on $U$ is comparable with $\rho$. By Lemma~\ref{gen:lem:changed-boundary}, successive returns starting in $U$ take $t$-time bounded below by a
positive constant and remain within
the local cubic model between returns.
Therefore, if a point remains in $U$ for $N$ returns, Lemma \ref{gen:lem:cubic-time} again gives $|K|\leq CN^{-3}$. Since $|\partial_t\eta|\geq c_0$, we may use $\eta$ instead of $t$ in the area integral. The same calculation as in the proof of Proposition~\ref{prop:cubic-example} then gives
\[
\operatorname{area}
(\mathcal E_N(\psi_\Sigma,U))
\leq\frac{C'}{N^2},
\]
where $\psi_\Sigma$ denotes the
first-return map of the modified page.

Suppose that a $C^2$ page regularization existed. By Lemma~\ref{gen:lem:changed-boundary}, the original return map extends as the identity on the boundary
arc $A_1$. Hence the regularized return map fixes the corresponding arc pointwise. Choose a fixed rectangle in the regularized surface whose image
lies in $U$. By Lemma~\ref{gen:lem:escape-lower}, its survivor set has area at least $c/N$. The regularizing homeomorphism preserves the interior area and conjugates the return maps. Its image is therefore contained in $\mathcal E_N(\psi_\Sigma,U)$, contradicting the upper bound $C'/N^2$ for large $N$. This proves that no $C^2$ page regularization exists, even after changing the page while preserving the binding and its framing.
\end{proof}
\medskip
\noindent\textit{2. Realization on the tight three-sphere.}
We now realize the local cubic model on the tight $S^3$. Write
\[
S^3=\{|z_1|^2+|z_2|^2=1\},
\qquad J=|z_2|^2/2\in[0,1/2],
\]
and use $t=\arg z_1$ and $\theta=\arg z_2$ away from the corresponding coordinate circles. The circle $J=0$ will be the binding. Set $\nu=1/3$ and
consider first
\[
\alpha_0=\nu(1/2-J)dt+J\,d\theta.
\]
This is a smooth contact form. Indeed, it is the restriction of the weighted standard Liouville form on $\C^2$, with positive weights $\nu$ and $1$. Varying $\nu$ from $1/3$ to $1$ gives a contact
isotopy to the standard form. Hence $\ker\alpha_0$ is tight.

Choose a smooth cutoff $\chi(J)$ equal to one near $J=0$ and zero near $J=1/2$, and define
\begin{equation}\label{gen:eq:global-cubic}
\alpha_\eps=\left(\nu(1/2-J)
-\frac{\eps}{3}\chi(J)(2J)^{3/2}
\cos(3\theta-t)\right)dt+J\,d\theta.
\end{equation}
The perturbation is $-(\eps/3)\chi(J)
\Rea(e^{-it}z_2^3)\,dt$. It is smooth near $J=0$ and vanishes near $J=1/2$,
so $\alpha_\eps$ extends smoothly to all of $S^3$. For sufficiently small $\eps>0$, the linear interpolation between
$\alpha_0$ and $\alpha_\eps$ remains contact. Thus $\ker\alpha_\eps$ is tight.

The angular velocity $d\theta/dt$ remains positive on the complement of the
binding, with the corresponding
transversality at the other coordinate circle. Consequently, the angular disks
$\theta=\mathrm{const}$ are global surfaces of section. Near $J=0$, the form~\eqref{gen:eq:global-cubic} agrees exactly with \eqref{gen:eq:cubic-alpha}, with $C=\nu/2$ and $z=z_2$. Theorem \ref{thm:cubic-example} therefore applies to every smooth page modification preserving this binding and
its framing.

\begin{rem}
Note that the obstruction here is dynamical, rather than a consequence of a particular singular coordinate expression. 
%The regularizing homeomorphism may mix radial and longitudinal variables.
Only continuity, conjugacy, and preservation of the interior area are used. Moreover, the argument only concerns the specified binding and framing, and makes no assertion about sections with a different binding. The estimate also uses the exact cubic first integral; no claim is made here for arbitrary higher-order perturbations.
\end{rem}

\begin{cor}\label{cor:nonopen}
Among smooth contact forms with the fixed binding and framing
of~\eqref{gen:eq:global-cubic}, smooth page regularizability is not open in the $C^\infty$ topology.
\end{cor}
\begin{proof}
Keep $\chi$ fixed and let $\eps\downarrow0$. Then $\alpha_\eps \to\alpha_0$ in $C^\infty$. For $\eps=0$, the Reeb vector field becomes
$(2/\nu)\partial_t+2\partial_\theta$.
Since $\nu=1/3$, the angular disk return map is the identity. The coordinate $J=\rho^2/2$ provides a smooth quadratic
regularization. However, for every sufficiently small $\eps>0$, Theorem~\ref{thm:cubic-example} excludes $C^2$ page regularization for every smooth section with the specified binding and framing.
\end{proof}

\section{A winding-interval relation on the tight three-sphere}
\label{sec:winding}
Let $\alpha$ be a contact form on the tight $S^3$ admitting a disk-like global surface of section with simple binding $\gamma$. Write
$T=\int_\gamma\alpha$ for the period of $\gamma$, and assume that its page-relative rotation number is $\sigma_\gamma>0$. Set
\begin{equation}\label{eq:short-winding}
 \beta=\sigma_\gamma^{-1},\qquad
 V=\frac{\vol(S^3,\alpha)}{T^2},\qquad
 \vol(S^3,\alpha)=\int_{S^3}\alpha\wedge d\alpha.
\end{equation}
We relate the interval between $\beta$ and $V$ to the relative winding of periodic Reeb trajectories. The relation between the contact volume
and the action of disk return maps also appears in~\cite{ABHS2018}.

Suppose that $\gamma$ is formally centrally symmetric, or satisfies the definite resonant normal-form hypothesis of
Theorem~\ref{gen:thm:definite}. In the first case, the quadratic regularization and Proposition~\ref{prop:global-book} give a transverse
disk family. In the second case, the local angular model has positive angular velocity at the blown-up binding. The construction in the proof
of Proposition~\ref{prop:global-book} applies as well: it uses only this local positivity and the positive closed form provided by
Lemma~\ref{lem:bounded-return}. It produces a transverse disk family to which the family version of the definite criterion applies, giving
smooth Reeb-time regularization. If a suitable transverse fibration already exists on $M_B$, the modifications may be confined to any
prescribed binding neighborhood.

Every regularized page has symplectic area $T$: by Stokes' theorem, $\int_\Sigma d\alpha=\int_\gamma\alpha=T$. Choose a smooth periodic symplectic trivialization of the regularized pages by a fixed round disk $D\subset\C$ of area $T$, using the boundary parameter $v\in\R/\Z$ defined by $v\mapsto\gamma(Tv)$. Indeed, the structure group of an oriented disk bundle with pointwise identified boundary reduces to $\operatorname{Diff}^+(D,\partial D)$, whose mapping class group is trivial. Thus a periodic smooth trivialization exists with
boundary identification $v\mapsto\gamma(Tv)$ on every page. The pulled-back page area forms are a periodic smooth family of
positive area forms, all of total area $T$. The parametric Moser theorem relative to the boundary makes this trivialization
symplectic while fixing its boundary parametrization. Denote the resulting traveling maps by $f_s:D\to D$ for $0\leq s\leq1$, with $f_0=\id$, and set $f=f_1$. Extend them to $s\geq0$ by $f_{s+j}=f_s\circ f^j$ for $j\in\N$. They preserve $\omega_0=dx\wedge dy$.

For distinct points $x,y\in D$, choose a continuous argument $\Theta_{x,y}(s)$ of $f_s(y)-f_s(x)$ and define
\[
 \wind_\infty(x,y)
 =\lim_{s\to\infty}\frac{\Theta_{x,y}(s)-\Theta_{x,y}(0)}{2\pi s},
\]
whenever the limit exists. It exists when both points are periodic, and, for each periodic $x$, for almost every $y$ (see
Lemma~\ref{lem:action-winding}). Our choice of boundary parameter fixes the lift of the boundary isotopy. Its translation number per
full turn of the page parameter is $\beta$. Indeed, on the blown-up binding torus, the transverse linearized flow makes $\sigma_\gamma$
meridional turns per longitudinal turn in the page framing. Taking successive returns to a fixed meridional page reverses this ratio,
so the induced longitudinal translation number is $\beta=\sigma_\gamma^{-1}$.

\begin{thm}\label{thm:winding}
Under the preceding hypotheses, every rational number strictly between $\beta$ and $V$ is the mean relative winding number of two
distinct interior periodic points of $f$.

More precisely, suppose $V\ne\beta$ and choose $0<\eps<|V-\beta|$. There exists an interior periodic point $x_\eps$ such that every rational number in
\[
 I_\eps=
 \begin{cases}
 (\beta,V-\eps),&V>\beta,\\
 (V+\eps,\beta),&V<\beta
 \end{cases}
\]
is $\wind_\infty(x_\eps,y)$ for some interior periodic point $y\ne x_\eps$. If $q$ is the prime period of $x_\eps$, the corresponding periodic Reeb trajectories are geometrically distinct unless the rational number belongs to the finite set
\begin{equation}\label{eq:self-winding-exceptions}
 \mathcal S_\eps=
 \{\wind_\infty(x_\eps,f^j(x_\eps)):1\leq j<q\}
 \subset q^{-1}\Z.
\end{equation}
In particular, there are no exceptions when $q=1$.
\end{thm}

\subsection{Action and winding on the disk}

Let $\lambda_0=\tfrac12(x\,dy-y\,dx)$ on $D$, so that $d\lambda_0=\omega_0$. On the boundary, $\lambda_0=T\,dv$, where $v$ is the chosen coordinate of period one. In the periodic trivialization, the contact form has the shape $\lambda_s+h_s\,ds$, with $d_D\lambda_s=\omega_0$. Since the boundary parametrization is fixed at each page, its $s$-derivative vanishes along the binding. Hence $\lambda_s|_{\partial D}=T\,dv$ and $h_s|_{\partial D}=0$. Thus there is a smooth periodic family of functions $g_s$ on $D$, with $g_s|_{\partial D}=0$, such that $\lambda_s=\lambda_0+d_Dg_s$. Writing $g(s,z)=g_s(z)$ and setting $H_s=\partial_sg_s-h_s$, we obtain
\begin{equation}\label{eq:disk-contact-normalization}
 \widehat\alpha=\lambda_0-H_s\,ds+dg,
 \qquad H_s|_{\partial D}=0.
\end{equation}
With $s$ as time, the characteristic field is $\partial_s+X_s$, where $\iota_{X_s}\omega_0=-d_DH_s$, and its hitting maps are $f_s$.

The associated action function is
\[
 a(z)=\int_0^1
 \bigl(\lambda_0(X_s)-H_s\bigr)(f_s(z))\,ds.
\]
If $\tau$ denotes the original Reeb return time, then
\begin{equation}\label{eq:action-return-time}
 da=f^*\lambda_0-\lambda_0,\qquad
 a=\tau+g_0-g_0\circ f,\qquad
 \int_D a\,\omega_0=\vol(S^3,\alpha).
\end{equation}
Indeed, the first identity follows by differentiating $f_s^*\lambda_0$; the second follows by integrating \eqref{eq:disk-contact-normalization} along a Reeb orbit; and the last is the return-time suspension formula, since the coboundary has zero integral against the invariant area.

For a periodic point $z$ of prime period $q$, write $a_\infty(z)=q^{-1}\sum_{j=0}^{q-1}a(f^j(z))$. The corresponding Birkhoff average also exists almost everywhere. On $\partial D$, $H_s=0$ and $\lambda_0=T\,dv$; hence the asymptotic boundary action equals $T$ times the translation number
of the boundary isotopy, namely
\[
 a_\infty(z)=T\beta\qquad(z\in\partial D).
\]
Moreover, $\int_D\omega_0=T$, so the normalized mean action is $T^{-2}\int_Da\,\omega_0=V$.

\begin{lem}\label{lem:action-winding}
For every interior periodic point $x$, the number $\wind_\infty(x,y)$ exists for almost every $y\in D$ and satisfies
\begin{equation}\label{equ:action-winding}
 a_\infty(x)=\int_D\wind_\infty(x,y)\,\omega_0(y).
\end{equation}
\end{lem}
\begin{proof}
This is the action--winding identity of~\cite{Bechara2023}; see also~\cite[Lemma~4.7]{HLOQS2026}. We recall the normalization. For $u\ne v$, the instantaneous winding kernel is
\[
 k_s(u,v)=
 \frac{\det(v-u,X_s(v)-X_s(u))}{2\pi|v-u|^2}.
\]
It is bounded by $\|DX_s\|_\infty/(2\pi)$. Integration by parts, using $H_s|_{\partial D}=0$, gives
\[
 \int_D k_s(u,v)\,\omega_0(v)
 =\lambda_0(X_s)(u)-H_s(u).
\]
For completeness, the term containing $X_s(v)$ equals $-H_s(u)$ by the distributional identity $\Delta_v\log|v-u|=2\pi\delta_u$ and integration by parts; the boundary term vanishes because $H_s|_{\partial D}=0$. The term containing $X_s(u)$ gives $\lambda_0(X_s)(u)$, using
$\int_D(v-u)/(2\pi|v-u|^2)\,\omega_0(v)=-u/2$ for the round disk centered at the origin. Thus no compact-support assumption on $X_s$ is needed.

Integrating this identity over $0\leq s\leq1$ and using area preservation shows that the area integral of the one-step winding is $a(u)$. Let $x$ have period $q$, and write $W_q(x,y)$ for the relative winding accumulated over the first $q$ steps. This is a bounded function of $y$, and
\[
W_{nq}(x,y)=\sum_{j=0}^{n-1}W_q(x,f^{jq}(y)),
\qquad
\int_D W_q(x,y)\,\omega_0(y)=q\,a_\infty(x).
\]
Birkhoff's theorem for $f^q$ gives the almost-everywhere limit of $W_{nq}(x,y)/(nq)$. Boundedness permits integration of the limit, giving~\eqref{equ:action-winding}; the remainder of fewer than $q$ steps does not affect the limit.
\end{proof}

\subsection{Proof of the winding interval}
\begin{proof}[Proof of Theorem~\ref{thm:winding}]
Suppose first that $V>\beta$. For the inverse map the action can be normalized as $a_{f^{-1}}=-a\circ f^{-1}$; its boundary mean action is $-T\beta$ and its normalized Calabi invariant is $-V$. The mean-action inequality of Hutchings, extended to general smooth area-preserving disk maps by Pirnapasov~\cite{Hutchings2016,Pirnapasov2024}, applied to $f^{-1}$, therefore gives an interior periodic point $x=x_\eps$ with $a_\infty(x)/T>V-\eps$. If $V<\beta$, applying the same inequality directly to $f$ gives $a_\infty(x)/T<V+\eps$. The point is interior because the boundary asymptotic action is $T\beta$. Let $q$ be its prime period.

By Lemma~\ref{lem:action-winding} and $\int_D\omega_0=T$, there is an interior point $y_*$ with
\[
 \wind_\infty(x,y_*)>V-\eps
 \quad\text{if }V>\beta,
 \qquad
 \wind_\infty(x,y_*)<V+\eps
 \quad\text{if }V<\beta.
\]
The strict inequality holds on a set of positive area. We may therefore choose $y_*$ outside the finite orbit of $x$ and recurrent under every positive iterate of $f$, by Poincar\'e recurrence on a full-measure set.

Put $g=f^q$ and consider the isotopy $g_s=f_{qs}$, $0\leq s\leq1$. Since $g(x)=x$, the path $s\mapsto g_s(x)$ is a loop in $\Int D$, hence contractible. Using a contraction of this loop and isotopy extension, it can be straightened by a loop of diffeomorphisms supported
in $\Int D$, equal to the identity at $s=0,1$ and null-homotopic relative to those endpoints. Composing with this loop gives an isotopy from $\id$ to $g$ which fixes $x$ at every time. Because the correction is a null-homotopic loop of diffeomorphisms, it changes neither the
relative winding of pairs nor the boundary isotopy. Thus on $D\setminus\{x\}$ the annular rotation number of $y_*$ is $q\wind_\infty(x,y_*)$, while the outer boundary rotation number is $q\beta$.

To avoid periodic points supported solely at the blown-up puncture, double $D$ along its boundary and remove the two copies of $x$. The resulting surface is an open annulus. Define the doubled map by $g$ on each copy. It preserves the sum of the two disk area measures, a finite invariant measure of full support. The doubled isotopy fixes both deleted points and determines an annular lift. The equator is invariant, and its rotation number for this lift is $q\beta$. Choose an equatorial point recurrent under every positive iterate; such a point exists for the boundary circle homeomorphism. In the first copy, $y_*$ is recurrent under every positive iterate and has rotation number $q\wind_\infty(x,y_*)$.

Franks' theorem for the open annulus \cite[Theorem~2.1]{Franks1992}, with the correction to its underlying fixed-point theorem recorded in
\cite{Franks2006}, applies precisely because both selected points are recurrent under every positive iterate. It realizes every rational rotation number strictly between theirs. In particular, for $r\in I_\eps\cap\Q$, it produces a periodic point of annular rotation number $qr$. Write $qr=p/d$ in lowest terms. The point has period $d$ for the doubled map. It is not on the equator, where the rotation number is $q\beta\ne qr$, nor at either deleted point. If necessary, identify the second disk with the first; this identification intertwines the two copies of $g$ and their chosen isotopies, so it preserves the assigned winding. We obtain an interior periodic point $y\ne x$ of $g$, and hence of $f$, with
$\wind_\infty(x,y)=r$.

The only points $y\ne x$ lying on the same $f$-orbit as $x$ are $f^j(x)$, $1\leq j<q$. Their windings form the finite set \eqref{eq:self-winding-exceptions}, contained in $q^{-1}\Z$, because the corresponding pair paths close after $q$ iterates. Outside this set, the two points determine geometrically distinct periodic Reeb trajectories. Finally, each rational strictly between $\beta$ and $V$ belongs to $I_\eps$ for a sufficiently small $\eps>0$.
\end{proof}

\subsection{Quadratic growth of periodic Reeb trajectories}
\begin{cor}\label{cor:quadratic-growth}
Under the hypotheses of Theorem~\ref{thm:winding}, assume $V\ne\beta$. Let $P(A)$ be the number of geometrically distinct prime periodic Reeb trajectories with action less than $a$. There exist constants $c>0$ and $A_0>0$ such that $P(A)\geq cA^2$ for every $A\geq A_0.$
In particular, $\liminf_{A\to\infty}\log P(A)/\log A\geq2$.
\end{cor}
\begin{proof}
Fix $\eps$ and the periodic point $x_\eps$ of prime period $q$ provided by Theorem~\ref{thm:winding}. Choose a nontrivial closed interval $I_\eps'\subset I_\eps$. For a reduced rational $r=a/b\in I_\eps'$, with $b>0$, the reduced denominator of $qr$ is $d=b/\gcd(b,q)\leq b$. The proof of Theorem~\ref{thm:winding} produces a point of period $d$ for $g=f^q$, hence of $f$-period at most $qd\leq qb$. The corresponding Reeb trajectory has action at most $qb\,\tau_{\max}$, where $\tau_{\max}=\max_D\tau<\infty$.

Each $f$-orbit splits into at most $q$ orbits under $f^q$, and the annular rotation number about $x_\eps$ is constant on each of these. Thus a single geometrically distinct Reeb trajectory can account for at most $q$ values of $r$. The number of reduced fractions in $I_\eps'$ with denominator at most $N$ is asymptotic to $3|I_\eps'|N^2/\pi^2$. Removing the finite set $\mathcal S_\eps$ does not affect this quadratic order. Taking $N$ proportional to $A/(q\tau_{\max})$ and dividing by $q$ gives the claimed bound. If there are already infinitely many prime trajectories of bounded action, the conclusion is immediate.
\end{proof}

\begin{cor}[Spatial isosceles three-body problem]
\label{cor:isosceles-growth}
Let $\mathfrak M\cong S^3$ be a compact subcritical energy hypersurface of the spatial isosceles three-body problem in the
parameter range considered in~\cite{HLOQS2026}. If $P_{\mathfrak M}(A)$ denotes the number of geometrically distinct prime periodic
trajectories of Reeb action less than $A$, then
$
P_{\mathfrak M}(A)\geq c_{\mathfrak M}A^2
$
for all sufficiently large $A$, where $c_{\mathfrak M}>0$.
\end{cor}
\begin{proof}
From the Hamiltonian system in \cite{HLOQS2026}, the Euler orbit admits a strict contact involution, and thus formally centrally symmetric. Hence, by Theorem \ref{thm:main}, it bounds a smoothly regularizable disk-like global surface of section, and~\cite{HLOQS2026} proves
$
\vol(\mathfrak M,\alpha)/T_e^2>1/(\rho_e-1),
$
where $T_e$ and $\rho_e$ are its Reeb action and transverse rotation number. Since its page-relative rotation is $\sigma_\gamma=\rho_e-1$, the claim follows directly from Corollary~\ref{cor:quadratic-growth}.
\end{proof}

\medskip
\noindent\textbf{Acknowledgements.}
LL is partially supported by the National Natural Science Foundation of China (Grant No.~12401238) and the Natural Science Foundation of Shandong Province (Grant No.~ZR2024QA188). LL thanks the School of Mathematics at Shandong University for its support. PS is partially supported by the National Natural Science Foundation of China (Grant No.~W2431007). LL and PS thank the Shenzhen International Center for Mathematics--SUSTech for its support.

\end{document}